%% file: AbSharp2-arxiv.tex
\documentclass[11pt,a4paper]{amsart}
\usepackage{amssymb}
\usepackage{verbatim, mathtools}
\usepackage[table]{xcolor}
\usepackage[colorlinks,citecolor=blue,urlcolor=blue]{hyperref}

\hypersetup{
    colorlinks=true,
    linkcolor=black, 
    linktoc=all,
    }

\newtheorem{theorem}{Theorem}[section]
\newtheorem{lemma}[theorem]{Lemma}
\newtheorem{proposition}[theorem]{Proposition}
\theoremstyle{definition}
\newtheorem{remark}[theorem]{Remark}

\newcommand{\PP}{\mathbb P}
\newcommand{\XX}{\mathbb X}
\renewcommand{\H}{\text{\textsf H}} 
\newcommand{\T}{\text{\textsf T}} 
\newcommand{\A}{\mathrm{A}}
\newcommand{\B}{\mathrm{B}}
\newcommand\q{\quad}
\newcommand\qq{\qquad}
\newcommand\sA{\mathcal{A}}
\newcommand\RR{\Bbb{R}}
\newcommand\resp{respectively}
\renewcommand\O{\mathrm{O}}
\newcommand\ccl{\cellcolor{blue!25}}

\newcommand\OO{\mathrm{O}}

\newcounter{mycount1}\newcounter{mycount2}\newcounter{mycount3}\newcounter{mycount}

\newenvironment{letlist}{\begin{list}{\rm(\alph{mycount3})}%
   {\usecounter{mycount3}\labelwidth=1cm\itemsep 0pt}}{\end{list}}

\usepackage[final]{showkeys}
\usepackage{breakurl}

\newcommand{\pos}{\succ 0}
\newcommand{\co}[1]{[t^{#1}]}
\newcommand{\lean}[1]{\unskip\nobreak\hfill\penalty50\hskip1em\null\nobreak\hfill
 {\normalfont\scriptsize\ttfamily[\detokenize{#1}]}}
\newcommand{\step}[1]{\par\smallskip\noindent\textit{#1.}\enspace}
\allowdisplaybreaks

\numberwithin{equation}{section}
\numberwithin{figure}{section}

\title[Alice/Bob coin-tossing game]{Who wins the generalized\\ Alice/Bob $\H\H$
\MakeLowercase{vs} $\H\T$ game?}
\author{Geoffrey R. Grimmett}
\address{[GRG] Centre for Mathematical Sciences, University of Cambridge, Cambridge CB3 0WB, UK}
\email{grg@statslab.cam.ac.uk}
\author{Hugo Grimmett}

\date{25 December 2026}

\begin{document}
\begin{abstract}
A fair coin is tossed $n$ times. Alice scores a point whenever the word $w_\A$ appears, and Bob
scores a point whenever the word $w_\B$ appears, where $w_\A$ and $w_\B$ are distinct words of the
same length $k\ge2$ in the alphabet $\{\H,\T\}$. The winner is the player with more points. 
For small $n$ the game is fair, whereas for large $n$ the winner may be identified in terms of certain indices
associated with the words. The threshold value of $n$ is established rigorously in terms of
these indices. 
This verifies a conjecture of Basdevant et al (see C.\ R.\ Math.\ Acad.\ Sci.\ Paris 363 (2025), 977--984). There is an exact formula for the
difference between the two winning-probabilities. The proofs use generating functions, together
with a count of certain circular strings. They are entirely analytic, 
and have been verified formally in Lean.
\end{abstract}
\maketitle
\setcounter{tocdepth}{1}




\tableofcontents
\hypersetup{
    colorlinks=true,
    linkcolor=blue,
    }

\section{Introduction}\label{sec:intro}
The following coin-tossing game enjoyed some prominence on $\XX$ in 2024. A fair coin is tossed $n$ times.
Alice scores one point at each appearance of two consecutive heads, and Bob scores one point each
time a head is followed immediately by a tail. The winner is the player who accumulates more
points. Who is the more likely to win?

This question was posed by Litt \cite{Litt}, and was answered by varying arguments by Ekhad and
Zeilberger \cite{EZ}, Segert \cite{Segert}, and Grimmett \cite{G}. In a more general version
of the question, we
are given two distinct words $w_\A$, $w_\B$, each having $k$ ($\ge2$) letters in the alphabet
$\{\H,\T\}$. Alice scores at each appearance of $w_\A$, and Bob at each appearance of $w_\B$. This
game is denoted $w_\A$ vs $w_\B$. The original game is $\H\H$ vs $\H\T$, and in that case Bob is more
likely than Alice to win when $n\ge3$ (see \cite{G}).

In this more general setting,
successive appearances of any given word may overlap. For example, $\H\H$ appears twice in $\H\H\H$,
whereas two appearances of $\H\T$ are always disjoint.
A word $w$ of length $k$ is said to \emph{overlap} itself at shift $i$, where
$1\le i<k$, if its last $k-i$ letters, in order, are the same as its first $k-i$ letters.
This is illustrated in Figure \ref{fig:crossoverlap}.
Write $\OO(w)$ ($\subseteq\{1,2,\dots,k-1\}$) for the set of such shifts.
Since the probability of a $k$-length
word appearing in any string of $k$ coin flips is independent of the choice of word,
each player scores the same
number of points on average. However, the points of a player whose word overlaps itself tend to
arrive in clusters. It turns out that such clusters are a disadvantage for winning,
and that the ordering of the two winning-probabilities is
determined by the sets $\OO(w_\A)$ and $\OO(w_\B)$. More precisely, once the probabilities differ, the more likely winner is the player
whose word has the lesser value of $C_{\frac12}(w,w)$ where
\begin{equation}\label{eq:g1}
C_t(w,w) = \sum_{i\in \OO(w)} t^i.
\end{equation}
The weight $(\frac12)^i$ is the probability of appending the unique sequence of $i$
bits that completes the overlapping occurrence, given the first occurrence.

As remarked above, for $\H\H$ vs $\H\T$, Bob has the advantage whenever $n\ge3$.
In the general game $w_\A$ vs $w_\B$,
Basdevant, H\'enard, Maurel-Segala, and Singh \cite{BHMS} proved that the two players are equally likely to win
when $C_{\frac12}(w_\A,w_\A)= C_{\frac12}(w_\B,w_\B)$. When these indices differ, say
$C_{\frac12}(w_\A,w_\A) > C_{\frac12}(w_\B,w_\B)$,
they conjectured (i) the value of $n$ ($n_0$, say) at which a strict advantage first occurs, and (ii) that
\begin{equation*}
\PP(\text{Alice wins}) <\PP(\text{Bob wins}) <\tfrac12,\qq n\ge n_0,
\end{equation*}
where $\PP$ denotes the generic probability measure.
The purpose of this paper is to prove this conjecture.

By different methods than those used here, Janson, Nica, and Segert
\cite{JNS} obtained asymptotic formulae for the two winning-probabilities, and
were thereby able to decide the more likely winner for sufficiently large values of $n$, say $n\ge N(w_\A,w_\B)$.
Their methods were based around an Edgeworth expansion for Markov
chains, and, being asymptotic, they did not yield a specific value for $N(w_\A, w_\B)$.

Here is an outline of the contents of this paper.
The main results are stated in Section \ref{sec:results}.
Section~\ref{sec:returns} contains an expression for 
the \lq advantage' of one player over the other
 in terms of first returns.
In Sections~\ref{sec:circular}--\ref{sec:logs}, counts of circular strings and bounds on
overlaps are used 
to determine the sign of the advantage.  The size of
the advantage is studied in Section~\ref{sec:half}, and 
the proof of the upper bound on the winning-probabilities is begun.
That proof is completed in Section~\ref{sec:half-analytic-proof}.
In Section~\ref{lean} is a description of the scope of the Lean verification.

\begin{remark}
During the preparation of this paper, Vaios Laschos posted the paper \cite{L} containing
the same results in a slightly more general setting than that considered here. 
His methods are very similar to those of the current paper,
though one difference is that the proofs presented here are entirely analytic.
The current work is independent of \cite{L} --- no reference was made to the contents of \cite{L}.
\end{remark}

\section{The results}\label{sec:results}
We introduce the notation needed to state when one player first gains an
advantage, how large it is and why neither player wins with probability $\frac12$.

\subsection{Notation}\label{ssec:overlap-notation}
It is convenient to write the words in the alphabet $\sA=\{0,1\}$ where $0$ represents $\H$ and $1$
represents $\T$. We write $w=w_1w_2\cdots w_k$ for the length-$k$ word whose $i$th entry is $w_i$.
A \emph{prefix} (\resp, \emph{suffix}) of $w$ is a sub-word of the form
$w_1w_2\cdots w_r$ (\resp, $w_sw_{s+1}\cdots w_k$).
A \emph{border} of $w$ is a sub-word that
is both a prefix and a suffix of $w$; a border is \emph{proper}
if its length is strictly less than that of $w$.
We call a word \emph{unbordered} if it has no non-empty proper
border.

Words with repeated letters are abbreviated in the natural way. 
For example,  $0111001$ is 
abbreviated to
$01^30^21$. A word is said to \emph{alternate} if every pair of consecutive letters is different.

For each integer $n\ge0$, let the $n$ bits be independent and uniformly distributed
on $\sA$. We write $\PP$ for the resulting probability measure. Let $N_U$ be the number of occurrences of the word
$U$, where overlapping occurrences are included.

Let $w_{\A}$, $w_{\B}$ be distinct words of
length $k\ge2$, and define the two \emph{winning-probabilities} and their difference by
\begin{gather*}
 W_A(n)=\PP(N_{w_\A}>N_{w_\B}),\quad W_B(n)=\PP(N_{w_\B}>N_{w_\A}),\\
 \Delta_n=W_B(n)-W_A(n).
\end{gather*}
For words $U$, $V$ of length $k$, let
\begin{equation*}
C_t(U,V)= \sum_{\substack{1\le i<k:\\ U_{i+1}\cdots U_k = V_1\cdots V_{k-i} }} t^i,
\qq t\in\RR,
\end{equation*}
in sympathy with \eqref{eq:g1}.

Write
\[
 a=C_t(w_{\A},w_{\A}),\quad b=C_t(w_{\B},w_{\B}),\quad c=C_t(w_{\A},w_{\B}),\quad d=C_t(w_{\B},w_{\A}),
\]
noting that $a$, $b$, $c$, $d$ are polynomials in the variable $t$ with degree not exceeding $k-1$.
For each such polynomial $p$,
we may write $p(t)=\sum_i p_it^i$.

\begin{figure}
\begin{equation*}
\begin{array}{r c c  c c c c c c c  c c c c  c c c c c c c}
i: &1&2&3&4&5&6&7\\
U: &0&1&\ccl 1&\ccl 0&\ccl 1&&&&\\
V:  &&&\ccl 1&\ccl 0&\ccl 1&1&1&\\
\end{array}
\end{equation*}
\caption{With $U=01101$ and $V=10111$, there is a cross-overlap from 
$U$ to $V$ at shift $2$. }\label{fig:crossoverlap}
\end{figure}

For $1\le i<k$, write the first letter of $V$ underneath letter $i+1$ of $U$.
We say that $U$ \emph{overlaps} $V$ at \emph{shift} $i$ if the last $k-i$ letters
of $U$ agree with the first $k-i$ letters of $V$. When $U$ and $V$ are distinct,
we call this a \emph{cross-overlap from $U$ to $V$}. A \emph{forward} cross-overlap is one from
$w_\A$ to $w_\B$ ($c_i=1$), and a \emph{reverse} cross-overlap is one from
$w_\B$ to $w_\A$ ($d_i=1$). This is illustrated in Figure \ref{fig:crossoverlap}.

When $U=V$ we speak of a \emph{self-overlap}. Thus $a_i=1$ means that $i$ is a \emph{period} of $\ensuremath{w_{\A}}$, or
equivalently that $k-i$ is a border length of $\ensuremath{w_{\A}}$. The \emph{index} of a word $U$ is $C_{1/2}(U,U)$.
The indices of Alice's and Bob's words are therefore $a(\tfrac12)$ and $b(\tfrac12)$.

The \emph{complement} of a binary word is obtained by interchanging $0$ and $1$
throughout, and its \emph{reversal} by reading the letters in reverse order.
Complementing both words preserves every match between letters and hence all four
overlap polynomials. Reversing both words turns a matching suffix and prefix into
a matching prefix and suffix at the same shift. Thus reversal preserves $a$ and $b$
and interchanges $c$ and $d$.

Both operations preserve the winning-probabilities. Indeed, applying the same
operation to the two words and to the sequence of tosses leaves each player's
score unchanged. In either case the map on sequences of $n$ fair tosses is a
bijection between equally likely outcomes.

Each coefficient of $a$ and $b$ is either $0$ or $1$, and both polynomials have degree at most $k-1$.
Consequently, evaluation at $t=\tfrac12$ distinguishes them. For two functions $f$, $g$ we
write $f \equiv g$ if
they are identical.

\begin{lemma}\label{index-injective}
We have $a \equiv b$ if and only if $a(\tfrac12)=b(\tfrac12)$.
\lean{main}
\end{lemma}

\begin{proof}
One implication is immediate. For the other, suppose $a\not\equiv b$ and let $j$ be the least value
with $a_j\ne b_j$. After interchanging the words if necessary, we may assume that $a_j=1$ and $b_j=0$. Then
\[
a(\tfrac12)-b(\tfrac12)
\ge 2^{-j}-\sum_{i=j+1}^{k-1}2^{-i}=2^{-(k-1)}>0,
\]
as required.
\end{proof}

\subsection{The likelier winner}
\begin{theorem}\label{main}\mbox{\hfil}
\begin{letlist}
\item
\cite{BHMS}
If $a\equiv b$,
then $\Delta_n=0$ for all $n$.

\item
Suppose $a \not\equiv b$.
Suppose without loss of generality that $a(\tfrac12)>b(\tfrac12)$,
and let $j$ be the least subscript with $a_j\ne b_j$.
Set $n_0=k+j$. Then
\[
 \Delta_n\begin{cases}
 =0 &\text{if } n<n_0,\\
 =2^{-n_0} &\text {if } n=n_0,\\
 \ge 2^{-n} &\text{if } n\ge n_0.
 \end{cases}
\]
We have $n_0\le 2k-1$, with equality if and only if $j=k-1$.
\end{letlist}
\lean{main}
\end{theorem}

The proof of Theorem~\ref{main} occupies Sections~\ref{sec:returns}--\ref{sec:logs}.
With $j$ as in part (b), the greatest length at which exactly one word has a border
is $k-j$, and this gives the threshold $2k-(k-j)$ of
\cite{BHMS}. Since $j\le k-1$, the uniform upper bound on $n_0$ follows. This bound is attained by
$w_{\A}=01^{k-2}0$, $w_{\B}=01^{k-1}$, since the only proper non-empty border of $w_{\A}$
has length one, and $w_{\B}$ is unbordered.

\subsection{The larger winning-probability}
\begin{theorem}\label{half}
\mbox{}
\begin{enumerate}
\item If $a\equiv b$, then $W_A(n)=W_B(n)<\frac12$ for all $n\ge0$.
\lean{half_a}
\item If $a(\tfrac12)>b(\tfrac12)$ then, with $n_0$ as in Theorem \ref{main},
\[
 W_A(n)
 \begin{cases} =W_B(n)<\tfrac12 &\text{if } n<n_0,\\
 <W_B(n)<\tfrac12 &\text{if } n\ge n_0.
\end{cases}
\]
\lean{half_b}
\end{enumerate}
When $a(\tfrac12)<b(\tfrac12)$, the conclusion of part (b) applies after interchanging Alice and Bob.
\end{theorem}

The proof of Theorem~\ref{half} begins in Section~\ref{sec:half} and is completed
in Section~\ref{sec:half-analytic-proof}.

Since $\PP(N_{w_\A}=N_{w_\B})=1-W_A(n)-W_B(n)$, the inequality $W_B(n)<\frac12$ is equivalent to
\[
 \Delta_n<\PP(N_{w_\A}=N_{w_\B}).
\]
That is to say, Bob's advantage is always less than the probability of a tie. When the indices differ
(or, equivalently, $a\not\equiv b$), the bound $\frac12$ cannot
be improved, since the probability of a tie tends to $0$ as $n\to\infty$ by
\cite[Thm 1.1]{JNS}. The situation can be different when $a\equiv b$; for $01$ vs $10$ the two scores differ by at most one, and
there is a tie with probability $\frac12$ for every $n\ge2$. Indeed, the number
of transitions from $0$ to $1$ less the number from $1$ to $0$ equals the last
bit minus the first, and these two bits are independent.

\begin{remark}\label{rem:three}
The player with the advantage wins with probability less than one half. For $00$ vs $01$, we have $W_A(3)=\frac14$ and $W_B(3)=\frac38$, and there is a tie with probability $\frac38$.
\lean{remark_three}
\end{remark}

\begin{remark}\label{rem:mono}
Bob's winning-probability need not increase with the number of tosses. For $010$ vs $011$, we have
$W_B(7)=\frac{51}{128}$ and $W_B(8)=\frac{50}{128}$.
\lean{remark_mono}
\end{remark}

\subsection{The size of the advantage}\label{ssec:2.4}
Let $s=1-2t$ and $w=t^k$, and define
\begin{align*}
 E=1+a+b-c-d,\q &Z=s((1+a)(1+b)-cd)+w(1+E),\\
 p=\{s(a+ab-cd)+wE\}/Z,\q
 &q=\{s(b+ab-cd)+wE\}/Z,\\
 U=pq,\q &H=s/Z+p+q .
\end{align*}

When $a(\frac12) \ne b(\frac12)$, interchange the players if
necessary so that their indices satisfy $a(\tfrac12)>b(\tfrac12)$. For the least shift
$j$ with $a_j\ne b_j$, we have $a_j=1$ and $b_j=0$; set $F=(a-b)/t^j$, a polynomial with
constant term one.

All expressions in this subsection are expanded as formal power series in $t$ about $t=0$.
The polynomials $a,b,c,d,E,F$ have rational coefficients. Since $Z(0)=H(0)=1$, the series
$Z^{-1}$ and $H^{-1}$ are defined by their unique formal power-series inverses. Thus $p,q,U,H^{-1}$
and $FE/Z^2$ have rational coefficients.

For a formal power series $G(t)=\sum_{r\ge0}g_rt^r$, the notation $[t^r]G(t)$ means its
coefficient $g_r$, a real number. In the next proposition it is applied to the entire product inside the
braces, including the finite sum.

\begin{proposition}\label{exact}
Let $a(\tfrac12)>b(\tfrac12)$. For each integer $m\ge0$,
\begin{equation}\label{finite}
 2^{n_0+m}\Delta_{n_0+m}
 =[t^m]\left\{
 \frac{FE}{Z^2}
 \sum_{r=0}^{\lfloor m/2\rfloor}
 \binom{2r+1}{r}\frac{U^r}{H^{2r+2}}
 \right\}.
\end{equation}
\lean{exact}
\end{proposition}

The proof of Proposition~\ref{exact} is given in Section~\ref{sec:returns}.
There follow some sample calculations of $\Delta_n$.
The coefficients
of $F$ up to degree $m$ require those of $a-b$ up to degree $m+j$. All subsequent divisions are by
series with constant term one, and the remaining operations may therefore be truncated at degree $m$.
For example, for $00$ vs $01$, we have $a=t$, $b=0$, $c=t$, and $d=0$. The first values are
\[
\begin{array}{c|rrrrrr}
 n&3&4&5&6&7&8\\ \hline
 2^n\Delta_n&1&2&3&7&14&24
\end{array}
\]
For $00$ vs $01$ with $100$ tosses, we take $m=97$ in \eqref{finite} to obtain
\[
 \Delta_{100}=\frac{35738289179539587978601128016}{2^{100}}
 =0.02819253915\ldots .
\]
Thus Bob wins about $2.819$ percentage points more often than Alice. 
The two winning-probabilities
are $0.45764\ldots$ and $0.48583\ldots$, and there is a tie with probability $0.05652\ldots$. The
accompanying programme \texttt{Advantage.js} evaluates \eqref{finite} by truncated series arithmetic
with integer coefficients.

For comparison, let $\theta=a(\tfrac12)-b(\tfrac12)$ and $e=E(\tfrac12)$. For fixed
length-$k$ words with $\theta>0$, the
asymptotic result is
\begin{equation}\label{asym}
 \Delta_n=\frac{2^{k/2}\theta}{2\sqrt{\pi e n}}+\O(n^{-1}).
\end{equation}
This follows from \cite[Thm 1.1, (4.19), (4.26)]{JNS}.
Section~\ref{sec:asymptotic} explains the application of this result and
shows how the same constant arises from the
square-root singularity of the signed generating function.
The exceptional pairs in \cite[Thms 7.1 and 7.2]{JNS} have equal self-overlaps and are excluded
here. For $00$ vs $01$, the
leading term is $1/(2\sqrt{\pi n})$.

\subsection{Proof outline}

The proofs use generating functions to keep track of the ways the two words
can overlap. Theorem~\ref{main} identifies which player is likelier to win
and gives the first toss at which an advantage can occur. The exact formula
in Proposition~\ref{exact} comes from counting the runs between successive
scoring words.

The proof of Theorem~\ref{main} then compares counts of circular strings and
uses bounds on overlaps. To prove Theorem~\ref{half}, we study a generating
function whose coefficients measure how far Bob's winning-probability is
below one half. A square-root identity, an averaging argument and coefficient
bounds establish the required positivity. For long words the overlap patterns
fall into four cases. The remaining short cases are checked separately.
Section~\ref{sec:asymptotic} uses the same square-root identity to explain the
leading constant in the large-$n$ advantage.

\section{First returns and the signed count}\label{sec:returns}
We consider the ways in which the game can proceed from one scoring point to the next.
This leads to an exact formula for the difference between the two winning-probabilities
and tells us how many tosses are needed before either player can have an advantage.

In a generating function we count strings by length using the variable $t$, so a string of length $m$
contributes a term $t^m$. For series $f,h$ we write $f\ge h$ if $[t^m]f\ge[t^m]h$
for every integer $m\ge0$. We shall use the notation introduced at the start of Section \ref{ssec:2.4}.

Let $X,Y\in\{\A,\B\}$, allowing $X=Y$. Suppose the random string up to a certain point has
suffix $w_X$.
For $m\ge1$, let $r_{XY}(m)$ count the strings of $m$ further letters for which
neither target word ($w_\A$ or $w_\B$)
appears at any of the first $m-1$ new letters, and furthermore $w_Y$ appears at the last.
The new occurrence of a target word may overlap the original one. Define
\[
 R_{XY}(t)=\sum_{m\ge1}r_{XY}(m)t^m,\qquad
 R=\begin{pmatrix}R_{\A\A}&R_{\A\B}\\R_{\B\A}&R_{\B\B}\end{pmatrix}.
\]
The row identifies the player who has just scored and the column identifies the next
player to score. For example, if $w_\A=00$ and $w_\B=01$, appending $1$ to $00$
gives $001$, so $[t]R_{\A\B}=1$.

Each entry of $R$ has zero constant term, since a further score requires at least one
new letter. Thus in each entry of $I+R+R^2+\cdots$, only powers $R^j$ with $j\le m$
can contribute to the coefficient of $t^m$. Here $I$ is the $2\times2$ identity matrix.
For $j\ge1$, the $(X,Y)$ entry of $R^j$ counts continuations ending at the $j$th
subsequent score, with $Y$ scoring then. Indeed, the scoring positions determine uniquely
where to split the continuation, and matrix multiplication sums over the intervening
players. The term $I$ counts the empty continuation. Summing over $j$ therefore counts
all continuations ending in $w_Y$, with any number of intervening scores. Hence
\[
 (I-R)^{-1}=\begin{pmatrix}1+a&c\\d&1+b\end{pmatrix}
 +\frac ws\begin{pmatrix}1&1\\1&1\end{pmatrix}.
\]
For $1\le m<k$, the final word $w_Y$ determines all $m$ new letters and is possible
precisely when $w_X$ overlaps $w_Y$ at shift $m$. For $m\ge k$, the first $m-k$ new
letters are arbitrary and the last $k$ form $w_Y$. This gives the same contribution
$\sum_{m\ge k}2^{m-k}t^m=w/s$ to each entry.
Inverting gives $R_{\A\A}=p$, $R_{\B\B}=q$ and $\det(I-R)=s/Z$.
Put $V=R_{\A\B}R_{\B\A}$. Then $H=1+U-V$. Each of $U=pq$ and $V$ is a product
of two entries of $R$, so its coefficients are non-negative and its coefficients
of $t^0$ and $t^1$ are both zero.

\begin{proof}[Proof of Proposition~\ref{exact}]
Let $M=M(t,u)$ count strings by length, with an additional weight $u^{N_{w_\A}-N_{w_\B}}$. We mark an arbitrary subset of the occurrences, with
weights $x=u-1$ and $y=u^{-1}-1$ for the occurrences of $\ensuremath{w_{\A}}$ and $\ensuremath{w_{\B}}$ respectively.
Each marked interval is a block of $k$ tosses spelling one of the two words, and its right endpoint is the position where that occurrence ends. Summation over
subsets gives the required weight. A cluster is a connected component of overlapping marked
intervals. Let $L_A$, $L_B$ be the series for clusters that start with the respective marks. Then
\[
 L_A=x(w+aL_A+cL_B),\qquad L_B=y(w+dL_A+bL_B).
\]
Here, consecutive marks in a cluster overlap. It is enough that each mark be consistent with the next. Indeed, the
part of the first interval that is covered by a later one is covered also by the second, so that consistency with
the later marks follows by iteration. On
decomposing a string into clusters and uncovered single letters, we obtain $M=1/(s-L_A-L_B)$. Let
$D=(1-ax)(1-by)-cdxy$ and $K=sD-wE(x+y)$. Since $xy=-x-y$,
\begin{equation}\label{emm}
 D(L_A+L_B)=wE(x+y),\qquad
 sM=1+\frac{wE(u+u^{-1}-2)}{K}.
\end{equation}
The coefficients of $u$ and $u^{-1}$ in $K$ are $-Zp$ and $-Zq$, and $K=s$ when $u=1$. Therefore,
$K=Z(H-pu-q/u)$.

We apply the linear functional $u^i\mapsto-\operatorname{sgn}(i)$. On $(u+u^{-1}-2)u^i$ it takes the
value $1$ at $i=1$, the value $-1$ at $i=-1$, and zero otherwise. Hence, with
$B(t)=\sum_{n\ge0}2^n\Delta_nt^n$,
\begin{equation}\label{signed}
 sB(t)=wE\big([u^1]-[u^{-1}]\big)K^{-1}.
\end{equation}
We expand $K^{-1}$ geometrically in $(pu+q/u)/H$. Only the powers $2r+1$ contribute, and they give the
difference $\binom{2r+1}r(p-q)U^r/(ZH^{2r+2})$ for each $r$. Since $U^r$ has no term of degree less than $2r$, only $2r\le m$ can
contribute after the factor $t^{k+j}$ has been removed. Using $Z(p-q)=s(a-b)$ gives
\eqref{finite}. It proves also that $\Delta_n=0$ for $n<n_0$, and that $\Delta_n=0$ for all $n$ if
$a\equiv b$.
\end{proof}

\step{A positive factor}
Let $J$ be the series with constant term $1$ that satisfies $J-1=VJ+UJ(J-1)$. Its successive
coefficients are uniquely determined and non-negative. We claim that, for $i\ge0$,
\begin{equation}\label{green}
 [u^i]K^{-1}=\frac{(pJ)^iJ}{Z(1-UJ^2)},\qquad [u^{-i}]K^{-1}=\frac{(qJ)^iJ}{Z(1-UJ^2)}.
\end{equation}
This is seen by multiplication by $K$, which cancels the non-zero powers of $u$ since $HJ=1+UJ^2$, and
which leaves the coefficient of $u^0$ equal to the constant series $1$ in $t$.
At each fixed length only finitely many powers of $u$ occur. For
unequal indices (when $a(\frac12)\ne  b(\frac12)$), 
\eqref{signed} becomes
\begin{equation}\label{factor}
 B(t)=t^{k+j}\frac{FE}{Z^2}\frac{J^2}{1-UJ^2}.
\end{equation}
The last factor is non-negative with constant term $1$. 
It therefore suffices for Theorem \ref{main} to
prove that $FE/Z^2$ has strictly positive coefficients in every degree, since its constant term is 
$1$ and the counts are integers.

\section{Circular strings and short words}\label{sec:circular}
We arrange the tosses in a circle and count the arrangements in which neither word
appears, even across the join. We use these counts to settle who is more likely to win
when either one word consists of a single repeated letter or the words have length at most four.

For the remainder of the proof of Theorem \ref{main}, we assume that $a(\tfrac12)>b(\tfrac12)$. Let $G$ be the
adjacency matrix whose rows and columns are indexed by all binary words of length $k$.
Its $(X,Y)$ entry is $1$ if deleting the first letter of the word $X$ and appending
one bit gives the word $Y$, and $0$ otherwise. To obtain $G_0$, delete both the rows
and the columns indexed by $w_\A$ and $w_\B$. Then
\begin{equation}\label{det}
 Z=\det(I-tG_0).
\end{equation}
Each entry of $G^k$ is $1$, since the unique sequence of $k$ appended bits leading
from any initial word to a prescribed final word is the final word itself.
On the subspace of constant vectors $G$ acts as multiplication by $2$, and
its action on the quotient is nilpotent, so that $\det(I-tG)=s$. The principal block of $(I-tG)^{-1}$
indexed by $\ensuremath{w_{\A}}$, $\ensuremath{w_{\B}}$ counts all returns, and has determinant $Z/s$. Block elimination with the
invertible block $I-tG_0$ gives the assertion.

For a polynomial $P$ with $P(0)=1$, we write $L_m(P)=-m[t^m]\log P$ for $m\ge1$. By factorisation over
the complex numbers,
\[
 L_m(Z)=\operatorname{tr}(G_0^m)=:T_m.
\]
By reading the appended bits, we may identify these closed walks with the binary strings of length $m$,
with a fixed origin, whose periodic repetition avoids both targets. The preceding $k$ bits determine
each state, even when $m<k$. At least one constant string remains since the indices differ. Therefore,
$1/Z$ has strictly positive coefficients. Here and below, we use the fact that the exponential of a
series with non-negative coefficients and positive linear term has strictly positive coefficients in
every degree. If neither word is constant, then $T_m\ge2$, and the same reasoning applies to
$(1-t)^2/Z^2$, whose logarithm has coefficients $(2T_m-2)/m$.

\step{Constant words}
If one of the words is constant, it must be $\ensuremath{w_{\A}}$. Then $F\ge0$. Moreover, $E\ge0$ since $c_i=d_i=1$
implies $b_i=1$ by the constant ends of $\ensuremath{w_{\B}}$. This settles also the case $k=2$, since the two
non-constant words of length two have equal indices.

\step{Lengths three and four}
Write $E_i=[t^i]E$. Suppose that neither word is constant. For $k=3$, $\ensuremath{w_{\A}}$ alternates and $\ensuremath{w_{\B}}$ has different endpoints. Thus
$F=1$, and at most one cross-overlap occurs at each shift. Since $a_2=1$, we have $E/(1-t)\ge0$. For
$k=4$, the possible proper periods are two and three, and they cannot coexist. Thus $F=1$ or $F=1-t$. We
check that $E/(1-t)\ge0$, with one exception. We use reversal and complementation
as described in Section~\ref{ssec:overlap-notation}.
\begin{enumerate}
\item If $\ensuremath{w_{\A}}$ alternates, we may take $\ensuremath{w_{\A}}=0101$ by complementation. If $c_1=1$ then $\ensuremath{w_{\B}}=1011$ and
$E=1-t+t^2$, and the case $d_1=1$ is similar by reversal and complementation. Assume then that neither direction has an overlap at shift one. Overlaps in both directions at shift two would give $\ensuremath{w_{\B}}=\ensuremath{w_{\A}}$, so that
$E_2\ge0$. If $c_3=d_3=1$, then $\ensuremath{w_{\B}}$ starts in $1$ and ends in $0$, which forces $c_2=d_2=0$. Thus
$E_2=1$ offsets $E_3=-2$. Otherwise $E_3\ge-1$.
\item In the other case, $\ensuremath{w_{\A}}$ has equal endpoints and $\ensuremath{w_{\B}}$ is unbordered, so that $c_3+d_3\le1$. If there is a cross-overlap at shift one, reverse both words if necessary so that
$c_1=1$. Then $c_2=0$, since consecutive overlaps would force a constant shared triple and the words
would be reversals of one another. Also $d_2=0$, since otherwise $\ensuremath{w_{\B}}$ has period three. Thus $E_1=-1$,
$E_2=0$, $E_3\ge0$. If there is no cross-overlap at shift one, the bound $E_2\ge-1$ suffices.
\item It remains that $c_2=d_2=1$ in the preceding case. We write $w_{\A}=xyvx$, $w_{\B}=vxxy$ with $y\ne v$.
At shift three a cross-overlap occurs in exactly one direction. By substitution, $F=1$, $E=1-2t^2$, and $Z=(1-t)Q_4$, where
$Q_4=1-t-t^2-t^4$. Thus
\[
 E/Z=1/(1-t)+t/Q_4+t^4/Z .
\]
\end{enumerate}
In the last case we multiply by $1/Z$. In all other cases we multiply the product of $F/(1-t)$ and
$E/(1-t)$ by $(1-t)^2/Z^2$. In each case, $FE/Z^2$ has strictly positive coefficients.

\section{A Fibonacci bound for cross-overlaps}\label{sec:fib}
An occurrence of one word may end with the opening letters of the other.
We show how these overlaps restrict one another and, in some cases, force a word
to overlap itself. We use the Fibonacci numbers to bound the combined effect of
these overlaps on the calculation in Section~\ref{sec:logs}.

Henceforth we suppose $k\ge5$, and neither word is constant. Let $Q=1-t-t^2$. The assumption of unequal indices
matters here. For $w_{\A}=01010$ and $w_{\B}=10101$, the self-overlap polynomials coincide and cross-overlaps occur in both directions at shift one, so that $[t]E/Q=1+0+0-1-1=-1$.
\begin{lemma}\label{fib}
For non-constant binary words of length $k\ge5$ with $a(\tfrac12)>b(\tfrac12)$, the coefficients $e_n=[t^n]E/Q$
are non-negative.
\lean{fibonacci}
\end{lemma}
\begin{proof}
Let $e_{-1}=0$. Then $e_0=1$, and $e_n=e_{n-1}+e_{n-2}+E_n$ for $n\ge1$. It is enough to consider
$n\le k-1$. Since $E_n\ge-2$, two consecutive values that are at least two suffice for all later
terms.

We shall use two observations about the overlaps defined in Section~\ref{ssec:overlap-notation}.
First, suppose that $c_i=d_h=1$ and $i+h<k$.
Write $w_\A=x_1\cdots x_k$ and $w_\B=y_1\cdots y_k$. The overlap at shift $i$
gives $x_{r+i}=y_r$ for $1\le r\le k-i$, and the overlap in the opposite direction
at shift $h$ gives $y_{r+h}=x_r$ for $1\le r\le k-h$. Thus, for $1\le r\le k-i-h$,
\[
 x_{r+i+h}=y_{r+h}=x_r,\qquad y_{r+i+h}=x_{r+i}=y_r.
\]
Hence $i+h$ is a period of each word, so that $a_{i+h}=b_{i+h}=1$.

Secondly, if $c_i=c_{i+m}=1$, then the common string at shift
$i$ has period $m$, by the equality of its prefix and suffix of length $k-i-m$. The same applies to $d$.

\step{A cross-overlap at shift one}
Suppose that $c_1=1$ or $d_1=1$. By Section~\ref{ssec:overlap-notation}, reversing
both words interchanges $c$ and $d$ and leaves $E=1+a+b-c-d$ unchanged.
We may therefore suppose that $c_1=1$. Then $d_1=0$, since otherwise the words alternate and have equal
indices. Also $c_2=0$, since a constant shared string of length $k-1$ would make the words reversals of
one another. We write $f_n=[t^n]1/Q$. These numbers start at $1,1$, and the recurrence gives
$f_n\le f_{n+1}\le2f_n$. For $1\le n<k$, each $d_i=1$ with $i<n$ costs $f_{n-i}$, and supplies two
self-overlaps at $i+1$ worth $2f_{n-i-1}$. These payments are disjoint, so that
\[
 e_n\ge [t^n](1-c)/Q-d_n.
\]
If $c_3=0$, we replace $c$ by $t+t^4/(1-t)$ to obtain the lower comparison $(1-t+t^2)/(1-t)$ for the
quotient, and this is sufficient since $d_1=0$. Otherwise the shared string $S$ of length $k-1$ has
period two and is non-constant, and hence it alternates. Only odd shifts contribute to $c$. We replace
$c$ by $t/(1-t^2)$ to obtain $1/(1-t^2)$ for the quotient. For odd $n\le k-2$, the equality $d_n=1$ would
force the even period $n+1$ in both words. This determines the two exterior letters from $S$, and makes
both words alternating. For odd $n=k-1$, $S$ is a palindrome, and $d_n=1$ equates the exterior letters,
so that the words are reversals of one another. Both possibilities are excluded.

\step{No cross-overlap at shift one}
In this case $e_0=e_1=1$. Suppose that cross-overlaps occur in both directions
at two consecutive shifts $i$ and $i+1$, so that $c_i=d_i=c_{i+1}=d_{i+1}=1$. Then the
prefix and suffix of length $k-i$ of each word are constant, with the two letters exchanged in the other
word. If the constants agree then $E_i=E_{i+1}=0$. Otherwise the runs are disjoint and $k\le2i$. For
$k=2i$ or $k=2i-1$ there is at most one intervening bit, which must join one of the runs. Both words
would then be unbordered. Thus cross-overlaps in both directions at consecutive shifts $i$ and $i+1$ with $E_i<0$ require $k\le2i-2$.

\step{No cross-overlap at shift two}
If $c_2=d_2=0$, then $e_2\ge2$, and $e_3\ge2$ unless $c_3=d_3=1$.
We need only consider this last case, in which $e_3\ge1$. For
$k\ge9$ both words have period six, so that a cross-overlap at shift four would give a constant suffix of length
at least six, and thus a constant word. Hence $e_4\ge3$ and $e_5\ge2$. For $5\le k\le8$ we have $e_4\ge2$,
since cross-overlaps in both directions at shift four force equal constant ends by the preceding observation. Thus $e_5\ge1$ when
needed. When $k\ge7$, both words overlap themselves at shift six, giving $e_6\ge3$ and then $e_7\ge2$
when needed.

\step{Cross-overlaps in both directions at shift two}
Since $c_2=d_2=1$, both words have period four. For $k\ge6$, a cross-overlap at shift three would give a constant suffix of length at
least four. A cross-overlap at shift four would give a suffix of period two and length at least four. Period four would then
give period two throughout that word, and the shared block would give the same for the other. Thus there is no cross-overlap
at shift three or four, and $e_2,e_3\ge0$, $e_4\ge2$. For $k\ge8$, a cross-overlap at shift five would give a suffix of length at
least six with periods three and four. In its first six letters, period four identifies the first with
the fifth and the second with the sixth, and this equates all three residue classes. Hence $e_5\ge2$. For
$k=6,7$ the weaker bounds $e_5,e_6\ge0$ suffice whenever needed. At $k=5$ cross-overlaps at shift three cannot
occur in both directions, since the constant end runs would overlap and cover each word. Thus
$e_3=e_2+e_1+E_3\ge0+1-1=0$, and $E_4\ge0$ by period four.

\step{Cross-overlaps in the same direction at shifts two and three}
It remains to consider a cross-overlap in just one direction at shift two.
By reversing both words if necessary, we may take $c_2=1$ and $d_2=0$, so that $e_2\ge1$. If $c_3=1$, we write $\ensuremath{w_{\A}}=xyS$, $\ensuremath{w_{\B}}=Suv$ with
$S=z^{k-2}$. An overlap $d_i=1$ with $i\le k-4$ gives period $i+2\le k-2$, which forces constancy. At most
one of $d_{k-2}$, $d_{k-1}$ equals one, since both would give $xy=uv$, a constant pair, and would force
reversal. We compare with $E_i=-1$ for $2\le i<k$, which gives $e_i=1$ throughout. If $d_{k-3}=0$, one
extra subtraction in the last two places costs at most one at either place. If $d_{k-3}=1$, period $k-1$
gives $x=v=z$, and $d_{k-2}=0$ since otherwise $\ensuremath{w_{\B}}$ is constant. The extra subtraction at $k-3$ costs
$1,1,2$ in the last three places. Both self-overlaps at $k-1$ add two, and this covers even a further
subtraction there.

\step{A cross-overlap in one direction at shift two and none at shift three}
We continue with $c_2=1$, $d_2=0$, now with $c_3=d_3=0$. Then $e_3\ge2$. Unless $e_4\ge2$, we have $e_4=1$
and $c_4=d_4=1$. This suffices at $k=5$. For $k\ge6$, cross-overlaps in both directions at shift five would force $k=6$ by the
preceding observation applied at shifts four and five. Then the four-letter suffix of $\ensuremath{w_{\A}}$ has period two by
$c_2=c_4=1$, and ends in equal letters by $c_4=c_5=1$. It is constant, which forces $c_3=1$. Thus
$e_5\ge2$, and $c_2=d_4=1$ gives period six for $k\ge7$, so that $e_6\ge3$.

\step{Cross-overlaps in opposite directions at shifts two and three}
Finally, let $c_2=d_3=1$ and $d_2=c_3=0$, so that $e_3\ge1$. For $k\ge8$ both words have period five.
A forward overlap at shift four would give $c_2=c_4=1$, so that $w_\A$ would have a suffix of length at least six with periods two and five, which is constant by
comparison of the first and sixth letters. A reverse overlap at shift four would give $d_3=d_4=1$, so that
$w_\B$ would have a constant suffix of length at least five. In either case period
five would force the entire word to be constant, contrary to our assumption. Thus $e_4\ge2$, and $e_5\ge3$ by period five.

For $5\le k\le7$, suppose that cross-overlaps occur in both directions at shift four, so that $c_4=d_4=1$. The suffix of $\ensuremath{w_{\A}}$ of length $k-2$, which is also the
prefix of $\ensuremath{w_{\B}}$, alternates by $c_2=c_4=1$ and $c_3=0$. The suffix of $\ensuremath{w_{\B}}$ of length $k-3$, which is also the
prefix of $\ensuremath{w_{\A}}$, is constant by $d_3=d_4=1$. For $k=7$ the parts of $\ensuremath{w_{\B}}$ overlap in two letters, which is
impossible. For $k=6$ they overlap in one, so that the first and sixth letters of $\ensuremath{w_{\B}}$ differ, in
contradiction of period five. For $k=5$ the words $uuxyx$ and $xyxuu$ are reversals of one another. Thus
$e_4\ge1$, $e_5\ge2$ by period five, and $e_6\ge1$ whenever these terms are needed.
\end{proof}

\section{Comparison of logarithms}\label{sec:logs}
We now combine the count of circular arrangements with the Fibonacci bound.
This completes the proof that, once the winning-probabilities differ, the player
whose word has the smaller index is more likely to win for every longer game.

The constant-word case was settled in Section \ref{sec:circular}; throughout this section both words
are non-constant.
Let $S$ be the set of positive degrees at which $F$ has coefficient $-1$, and let
$P=1-\sum_{i\in S}t^i$. Since $j\ge2$, we have $S\subseteq\{1,\ldots,k-3\}$. Now
\[
 \frac{FE}{Z^2}=\frac FP\cdot\frac EQ\cdot\frac{PQ}{Z^2}.
\]
The first factor is non-negative since $F-P\ge0$ and $1/P\ge0$, and the second is non-negative by Lemma
\ref{fib}. Both have constant term one. With $\ell_m=L_m(Q)$, it remains to show that
\begin{equation}\label{goal}
 2T_m\ge L_m(P)+\ell_m\quad(m\ge1),
\end{equation}
with strict inequality when $m=1$. This is enough since the difference of the two sides is
$m[t^m]\log(PQ/Z^2)$.

To see how $L_m(P)$ depends on $S$, write
\[
 -\log P=\sum_{h\ge1}\frac1h\left(\sum_{i\in S}t^i\right)^h.
\]
The coefficient of $t^m$ in the $h$th power counts the ordered $h$-tuples of
elements of $S$ whose sum is $m$, with repetitions allowed. Thus enlarging $S$
cannot decrease $L_m(P)$. Taking $S$ to be the set of all positive integers
gives the upper bound $2^m-1$, since
$1-\sum_{i\ge1}t^i=(1-2t)/(1-t)$. Logarithmic differentiation gives $\ell_1=1$, $\ell_2=3$, and
$\ell_{m+2}=\ell_{m+1}+\ell_m$, so that the next four values are $4,7,11,18$.

\subsection{Circular lengths below the word length}
We call $w_\A$ and $w_\B$ the \emph{forbidden words}, since $T_m$ counts the
strings of length $m$ whose periodic repetition contains neither word.
For $m<k$, a forbidden word can occur in the periodic repetition of a string of length $m$ only if $m$
is a period of the word. It then excludes at most $m$ strings,
namely the rotations of its first $m$ letters.

\step{One and two}
We have $2T_1=4>2$. At $m=2$, $T_2=4$ unless a word alternates. In that case the word must be $\ensuremath{w_{\A}}$, and
$j=2$. Since $w_\A$ has period four, we have $[t^2]F=a_4-b_4=1-b_4\ge0$,
so $2\notin S$. Thus $L_2(P)\le1$ and $2T_2\ge4$. If no word
alternates, then $L_2(P)+\ell_2\le3+3<8=2T_2$.

\step{Three}
If neither word has period three, then $T_3=8$. If exactly one does, then $T_3\ge5$. Either $\ensuremath{w_{\A}}$ alternates
and $2\notin S$ as above, or $w_\A$ has period three and $j=3$.
In the latter case $3\notin S$, since $w_\A$ has period six if $k>6$,
while $F$ has degree less than three if $k\le6$.
In either case the logarithm expansion gives $L_3(P)\le4$. If both
words have period three, every self-overlap of length at least two requires a shift divisible by three,
since two consecutive comparisons at any other shift equate all three residue classes. Thus only the last
shift can differ, so that $F=1$ and $L_3(P)=0$. Both constant strings remain.

\step{Four}
If $\ensuremath{w_{\A}}$ alternates, it excludes two rotations and the other word excludes at most four, so that
$T_4\ge10$. Since $2\notin S$, only elements of $S$ belonging to $\{1,3,4\}$
can contribute to the coefficient of $t^4$ in $-\log P$. Including all three gives
$L_4(P)\le9$. If at most one word has period four, then $T_4\ge12$, and $15+7\le24$ suffices. Otherwise
both words have period four and neither alternates. Their four-bit blocks have no non-trivial cyclic
symmetry. Self-overlaps of length at least four thus occur exactly at multiples of four. Hence $j\ge k-3$,
$S\subseteq\{1,2\}$, $L_4(P)\le7$, and $T_4\ge8$.

\step{Five and above}
For $5\le m<k$, we have $T_m\ge2^m-2m$. Also $\ell_m\le2^m-4m$ by induction from $\ell_5=11$, using
$\ell_{m+1}\le2\ell_m$ and $4(m+1)\le8m$. This proves \eqref{goal} for $m<k$.

\subsection{Longer circles}
Let $A_n$ be the number of linear strings of length $n$ that avoid both words. For $n<k$ we have
$A_n=2^n$, and for $n\ge k$,
\[
 A_n\ge2A_{n-1}-2A_{n-k}.
\]
This holds since a failed extension ends with a forbidden word, and begins with an avoiding prefix of
length $n-k$. 
Here, an \emph{avoiding} prefix is a prefix containing no occurrence of either target word.
If $1<\lambda<2$ and $(2-\lambda)\lambda^{k-1}\ge2$, it follows by induction that
$A_n\ge\lambda A_{n-1}$, since $A_{n-1}\ge\lambda^{k-1}A_{n-k}$ at the induction step. Consider the $A_m$
strings of length $m\ge k$ which avoid both targets linearly. If a forbidden occurrence crosses the join,
there remains a contiguous linear block of length $m-k$, which therefore avoids both targets. For a fixed
target and starting position, this block determines the whole string. There are $k-1$ possible starting
positions across the join. Thus, provided that $\lambda^k\ge2(k-1)$,
\begin{equation}\label{avoid}
 T_m\ge A_m-2(k-1)A_{m-k}
 \ge \lambda^m-2(k-1)\lambda^{m-k},
\end{equation}
where we use $A_{m-k}\le A_m/\lambda^k$ before $A_m\ge\lambda^m$.

\step{Length five}
We take $\lambda=9/5$, which satisfies both conditions. Here $L_m(P)\le\ell_m$. At $m=5$ at most ten
strings are forbidden, so that $T_5\ge22$. At $m=6$ the last bound in \eqref{avoid} exceeds $18=\ell_6$. It
grows by a factor $9/5$ at each step, whereas $\ell_{m+1}/\ell_m\le5/3$ for $m\ge5$. The last holds since
$\ell_6/\ell_5=18/11$, and the map $x\mapsto1+1/x$ preserves the interval $[3/2,5/3]$.

\step{Lengths at least six}
Let $\lambda=2-8/2^k\ge15/8$. Bernoulli's inequality gives
\[
 (2-\lambda)\lambda^{k-1}
 =4(1-4/2^k)^{k-1}\ge4(1-4(k-1)/2^k)>2,
\]
since $(k-1)/2^k$ is decreasing. Also $(15/8)^k\ge2(k-1)$ by induction.

Let $r=k-3$. We claim that $L_m(P)\le\lambda^m+r-1$. To see this, we enlarge $S$ to $\{1,2,\ldots,r\}$. The
reciprocal roots of the resulting polynomial are the roots of $f(X)=X^r-X^{r-1}-\cdots-1$, and
\[
 (X-1)f(X)=X^r(X-2)+1.
\]
For $R>1$ sufficiently close to one we have $R^r(2-R)>1$, since the derivative at one is $r-1>0$. On the
circle $|X|=R<2$, the modulus of $X^r(X-2)$ therefore exceeds one. By Rouch\'e's theorem, the product has
exactly $r$ roots inside this circle, counted with multiplicity. We remove the root one and let $R$
decrease to one, to find that $f$ has $r-1$ roots of modulus at most one. The remaining root lies in
$(1,\lambda)$ since $f(1)<0$ and $(2-\lambda)\lambda^r=(1-4/2^k)^r<1$. The claim
follows by summing the $m$th powers.

Finally, we claim that
\[
 \ell_m+(5k-8)\lambda^{m-k}\le\lambda^m\qquad(m\ge k\ge6).
\]
For $m=k=6$, this holds since $\ell_6+22=40<(15/8)^6$. Each of $\ell_k$ and $5k-8$ grows by a factor at most
$5/3$, and this gives the bound with $(15/8)^k$ for $m=k$. For larger $m$ we use the same ratio bound for
$\ell_m$. Since $\lambda^{m-k}\ge1$, we obtain
\[
 L_m(P)+\ell_m\le\lambda^m+k-4+\ell_m
 \le 2\lambda^m-4(k-1)\lambda^{m-k}\le2T_m.
\]
This proves \eqref{goal}. By exponentiation, $PQ/Z^2$ is strictly positive in every degree, and hence so
is $FE/Z^2$. Theorem \ref{main} now follows by \eqref{factor}.

\section{The larger winning-probability}\label{sec:half}
We prove that each player wins with probability strictly less than $\frac12$
when the indices are equal, when one word consists of a single repeated letter,
and when the words are sufficiently long. We also explain how the generating
function of the advantage gives the same constant as the probability estimate
in Section~\ref{ssec:2.4}. Section~\ref{sec:half-analytic-proof} deals with the
remaining word pairs.

We begin the proof of Theorem \ref{half}. Suppose first that
$a\equiv b$. By Theorem \ref{main},
$W_A(n)=W_B(n)$, and it suffices that a tie has strictly positive probability.
If one of the two constant strings
of length $n$ contains neither $\ensuremath{w_{\A}}$ nor $\ensuremath{w_{\B}}$, it gives a tie. Otherwise $\ensuremath{w_{\A}}$ and $\ensuremath{w_{\B}}$ are the two constant
words, and an alternating string gives a tie since $k\ge2$. This proves part (a).

We assume henceforth that $a(\tfrac12)>b(\tfrac12)$. In the light of Theorem \ref{main}, it is enough to prove that
$W_B(n)<\frac12$ for $n\ge0$. Let
\[
 Y_n=2^n(1-2W_B(n)),\qquad Y(t)=\sum_{n\ge0}Y_nt^n.
\]
Thus $Y_n$ is the number of strings of length $n$ with $N_{w_\A}\ge N_{w_\B}$, less the number with $N_{w_\A}<N_{w_\B}$. We
need to show that $Y_n>0$ for all $n$.

\subsection{A square root}
Let
\[
 \kappa=1-a+b,\qquad \xi=a+ab-cd,
\]
and let $\rho$ be the unique series with constant term one that satisfies
\begin{equation}\label{rho}
 \rho^2=(1+a+b)^2-4cd+\frac{4wE}s=\kappa^2+4\xi+\frac{4wE}s.
\end{equation}
We write $g=1/(s\rho)$.
\begin{lemma}\label{root}
We have that $Zg\ge0$, and
\begin{align}
 Y&=\frac1s\left(1-\frac{4wE}{s\rho(\rho+\kappa)}\right),\label{Yone}\\
 ZpY&=\xi+wE\kappa g.\label{Ytwo}
\end{align}
\lean{root}
\end{lemma}
\begin{proof}
Let $g_0=[u^0]K^{-1}$. This is a series in $t$ whose coefficient of $t^n$ is
$[t^nu^0]K^{-1}$. By \eqref{green}, $Zg_0=J/(1-UJ^2)$, and this is non-negative since $J\ge0$ and
$U\ge0$. We shall see that $g_0=g$. The number of strings of length $n$ with $N_{w_\A}-N_{w_\B}=i$ is $[t^nu^i]M$. We sum \eqref{emm} over the negative powers
of $u$. The sum of the second differences telescopes, and we obtain by \eqref{green} that
\begin{equation}\label{bobwins}
 \sum_{n\ge0}2^nW_B(n)t^n=\frac{wE}s\left([u^0]-[u^{-1}]\right)K^{-1}=\frac{wE}s\,(1-qJ)g_0.
\end{equation}

Let $\phi=1/(1-pJ)$ and $\psi=1/(1-qJ)$. Since $HJ=1+UJ^2$,
\[
 K=Z(H-pu-q/u)=\frac ZJ(1-pJu)(1-qJ/u).
\]
We set $u=1$ to obtain $s=Z/(J\phi\psi)$. Therefore,
\[
 Zp=\frac{Z}{J}\cdot\frac{\phi-1}{\phi}=s\psi(\phi-1),\qquad Zq=s\phi(\psi-1).
\]
The difference is $s(\phi-\psi)=Z(p-q)=s(a-b)$, whence $\phi=\psi+a-b=\psi+1-\kappa$. Since
$Zp=s\xi+wE$, it follows that
\begin{equation}\label{quad}
 \psi(\psi-\kappa)=\xi+\frac{wE}s .
\end{equation}
Hence $(2\psi-\kappa)^2=\rho^2$, and so $\rho=2\psi-\kappa$ since each side has constant term one. Next,
\[
 g_0=\frac{J}{Z(1-pJ\cdot qJ)}=\frac1{s\phi\psi(1-pJ\cdot qJ)}=\frac1{s(\phi+\psi-1)}=\frac1{s\rho}=g.
\]
By \eqref{bobwins}, $Y=s^{-1}-2wEg/(s\psi)$, and \eqref{Yone} follows since $2\psi=\rho+\kappa$. Finally,
$Zp=s\psi(\psi-\kappa)$ by \eqref{quad}, and therefore
\[
 ZpY=\psi(\psi-\kappa)-2wE(\psi-\kappa)g=\xi+\frac{wE}s-2wE(\psi-\kappa)g.
\]
Since $s^{-1}=\rho g=(2\psi-\kappa)g$, the right side equals $\xi+wE\kappa g$.
\end{proof}

\subsection{Asymptotics of the signed generating function}\label{sec:asymptotic}
We show how the constant in \eqref{asym} arises from the generating
function $B(t)=\sum_{n\ge0}2^n\Delta_nt^n$. We first work with formal
series. We shall evaluate only polynomials and $B$ itself, so no assertion
about the convergence of an auxiliary series is needed.

\step{Positivity at the endpoint}
Put $t_0=\frac12$, $w_0=2^{-k}$, $\theta=a(t_0)-b(t_0)>0$ and $e=E(t_0)$.
We claim that $e>0$. If one word is constant, Section~\ref{sec:circular}
gives $E\ge0$ coefficientwise and $E(0)=1$. For two non-constant words of length at least five,
Lemma~\ref{fib} gives $f=E/(1-t-t^2)\ge0$. Write
$S_m=\sum_{i=0}^{m-1}2^{-i}[t^i]f$. Since $\deg E<k$ and $f(0)=1$,
\[
 e=S_k-\tfrac12 S_{k-1}-\tfrac14 S_{k-2}
 \ge\tfrac14 S_k\ge\tfrac14.
\]
For $2\le k\le4$ the same strict positivity follows from the short-word
cases in Section~\ref{sec:circular}. Indeed, non-negative partial sums
of the coefficients of $E$, starting with $1$, give $E(\frac12)>0$ by
summation by parts. In the exceptional case $E=1-2t^2$, so $e=\frac12$.

\step{An identity involving only polynomials and the signed series}
Write
\[
 P=Zp=s\xi+wE,\quad Q=Zq=s(b+ab-cd)+wE,\quad
 \mathcal U=wE,\quad D=a-b.
\]
Let $L_0=s+P+Q$, $T=s\rho$ and $F_0=s(s\kappa^2+4P)$.
By \eqref{rho} we have $T^2=F_0$. The identities in the proof of
Lemma~\ref{root} give $2s\phi\psi=L_0+T$. By \eqref{bobwins} and the
corresponding identity for Alice,
\[
 s\phi\psi B=\mathcal U g(\phi-\psi)=\mathcal U gD.
\]
Multiplying by $2T$ and using $Tg=1$ gives
$(L_0T+F_0)B=2\mathcal U D$. Squaring after rearrangement yields
\begin{equation}\label{B-root}
 (2\mathcal U D-F_0 B)^2=(L_0 B)^2 F_0 .
\end{equation}
This holds numerically for $0\le t<t_0$, since $|\Delta_n|\le1$ ensures
absolute convergence and hence justifies the products of series.

\step{Choice of sign}
Put $x=\sqrt{1-2t}$, so that $t=(1-x^2)/2$. Regard the polynomials
above as functions of $x$ by this substitution. At $x=0$ we have
$P=Q=\mathcal U=w_0e>0$ and $D=\theta>0$. Hence
$R(x)=\sqrt{x^2\kappa^2+4P}$ is positive near zero, and $F_0=x^2 R(x)^2$.
For sufficiently small $x>0$ we have $L_0>xR(x)$ and $\mathcal U D>0$.
Moreover, $B(t)\ge0$ by Theorem~\ref{main}. The negative sign in
$2\mathcal U D-F_0 B=\pm L_0 BxR(x)$ would imply
$2\mathcal U D=xR(x)(xR(x)-L_0)B\le0$. Thus
\[
 xB((1-x^2)/2)=\mathcal H(x),\qquad
 \mathcal H(x)=\frac{2\mathcal U D}{(L_0+xR(x))R(x)}.
\]
The denominator is non-zero near zero, and $\mathcal H$ is differentiable
at zero with $\mathcal H(0)=\theta/(2\sqrt{w_0e})$. Since
$(\mathcal H(x)-\mathcal H(0))/x$ tends to $\mathcal H'(0)$, we obtain
\[
 B(t)=\frac{\theta}{2\sqrt{w_0e}}(1-2t)^{-1/2}+\O(1)
 \quad\text{as }t\uparrow t_0.
\]

\step{Comparison with the coefficient asymptotic}
By the binomial theorem,
\[
 [t^n](1-2t)^{-1/2}=2^{-n}\binom{2n}{n}.
\]
To find the asymptotic value, write $\mathcal W_n$ for the Wallis product
\[
 \mathcal W_n=\prod_{j=1}^n\frac{(2j)^2}{(2j-1)(2j+1)}.
\]
Cancelling factors gives
$\mathcal W_n(2n+1)\{4^{-n}\binom{2n}{n}\}^2=1$.
Since $\mathcal W_n\to\pi/2$, the coefficient above is asymptotic to
$2^n/\sqrt{\pi n}$. Thus the singular term contributes the leading
term in \eqref{asym} after division by $2^n$.

A bounded remainder on the real interval need not have small coefficients.
For example, the coefficient of degree $n$ in $1/(1+2t)$ is $(-2)^n$.
For the full estimate we use \cite[Theorem~1.1, (1.5), (1.6) and (4.19)]{JNS}.
Here the letters are independent and uniform, and the two words are distinct
and of equal length. The exclusions in that theorem concern words of length
one or a particular pair of reversed words. Reversal preserves every
self-overlap, so neither exclusion applies. The
variance parameter in that theorem is $\sigma^2=2w_0e$. The two estimates are
\begin{align*}
 W_A(n)&=\frac12+\frac{-\theta-1}{2\sqrt{2\pi\sigma^2 n}}+\O(n^{-1}),\\
 W_B(n)&=\frac12+\frac{\theta-1}{2\sqrt{2\pi\sigma^2 n}}+\O(n^{-1}).
\end{align*}
Subtracting the first from the second gives
$\Delta_n=\theta/(2\sqrt{\pi w_0 e n})+\O(n^{-1})$, as in \eqref{asym}.

\subsection{Constant words}
Suppose that one of the words is constant. As in Section \ref{sec:circular}, that word is $\ensuremath{w_{\A}}$, and we may
take $w_\A=0^k$ by complementing both words if necessary
(see Section~\ref{ssec:overlap-notation}). The word $\ensuremath{w_{\B}}$ is not constant, since the two constant words have equal
indices. Let $i$ be the number of zeros that precede the first $1$ of $\ensuremath{w_{\B}}$, and $i'$ the number that follow
its last $1$. Then
\[
 a=\sum_{l=1}^{k-1}t^{k-l},\qquad c=\sum_{l=1}^{i}t^{k-l},\qquad d=\sum_{l=1}^{i'}t^{k-l}.
\]
\begin{lemma}\label{const}
Let $\ensuremath{w_{\A}}=0^k$, and let $\ensuremath{w_{\B}}$ be non-constant.
\begin{enumerate}
\item We have that $\xi\ge0$, $E\ge0$, and $\kappa g\ge0$.
\lean{constant_a}
\item The series $t/(Zp)$ has strictly positive coefficients in every degree.
\lean{constant_b}
\end{enumerate}
\end{lemma}
\begin{proof}
(a) It was noted in Section \ref{sec:circular} that $E\ge0$. For $1\le l\le\min\{i,i'\}$, the word $0^l$ is a
border of $w_\B$, so that $b\ge\sum_{l=1}^{\min\{i,i'\}}t^{k-l}$. Since $\max\{i,i'\}\le k-1$, we have
\[
 ab\ge\sum_{l=1}^{\min\{i,i'\}}\ \sum_{l'=1}^{\max\{i,i'\}}t^{2k-l-l'}=cd,
\]
and hence $\xi\ge0$.

Let $h=a-b+2tb$. Then $h\ge0$, since $a_n=1$ for $1\le n<k$. Since
$1-a=(s+w)/(1-t)$ and $1+a=(1-w)/(1-t)$, we have $s(1+a)+2w=1-a$, and therefore
\[
 s(1+a+b)+2w=1-a+sb=1-h.
\]
We multiply \eqref{rho} by $s^2$ and complete the square to obtain
\[
 s^2\rho^2=(1-h)^2-4\gamma\gamma',\qquad \gamma=w+sc,\quad \gamma'=w+sd.
\]
By Lemma \ref{root},
\begin{equation}\label{kg}
 \kappa g=\frac\kappa{1-h}\left(1-\frac{4\gamma\gamma'}{(1-h)^2}\right)^{-\tfrac12}.
\end{equation}
Now $\kappa=1-h+2tb$, so that $\kappa/(1-h)=1+2tb/(1-h)\ge0$. The binomial series for $(1-X)^{-\tfrac12}$ has
non-negative coefficients, and it is therefore enough that $\gamma/(1-h)$ and $\gamma'/(1-h)$ are
non-negative. We have
\[
 \gamma=t^{k-i}\left(1-\sum_{r=1}^i t^r\right),\qquad
 \frac{\gamma}{1-h}=t^{k-i}\left(1+\frac{h-\sum_{r=1}^i t^r}{1-h}\right).
\]
Let $1\le n\le i$. The word $\ensuremath{w_{\B}}$ has the letter $1$ in place $i+1$ and the letter $0$ in place $i+1-n$, so
that $n$ is not a period of $\ensuremath{w_{\B}}$. Hence $b_n=0$ and $h_n\ge a_n=1$. This proves that $\gamma/(1-h)\ge0$, and
the statement for $\gamma'$ follows by reversal.

(b) Let $\ensuremath{w_{\A}}'=10^{k-1}$. We shall prove that
\begin{equation}\label{border}
 Zp=t\det(I-tG_1),
\end{equation}
where $G_1$ is obtained from $G$ in Section \ref{sec:circular} by deleting the rows and
columns indexed by the distinct words in $\{w_\A,w_\A',w_\B\}$. If $w_\A'=w_\B$,
only two rows and two columns are deleted. Let $\Gamma$ be obtained from $I-tG$ by
deleting just the row and column indexed by $w_\B$. The argument for \eqref{det},
applied to the single word $\ensuremath{w_{\B}}$, gives $\det\Gamma=s(1+b)+w$, and hence
\[
 Z-\det\Gamma=s(a+ab-cd)+wE=Zp.
\]
The states that lead to $\ensuremath{w_{\A}}$ are $\ensuremath{w_{\A}}$ and $\ensuremath{w_{\A}}'$. Thus the column of $\Gamma$ indexed by $\ensuremath{w_{\A}}$ is
$e_{w_\A}-t(e_{w_\A}+e_{\ensuremath{w_{\A}}'})$, where $e_X$ is the unit vector at $X$, and where $e_{\ensuremath{w_{\A}}'}$ is omitted if $\ensuremath{w_{\A}}'=\ensuremath{w_{\B}}$. The
determinant is linear in this column, and its value is $Z$ when the column is replaced by $e_{w_\A}$.
Therefore, $Zp=t\det\Gamma'$, where $\Gamma'$ is obtained from $\Gamma$ by the replacement of this column by $e_{w_\A}+e_{\ensuremath{w_{\A}}'}$. If
$\ensuremath{w_{\A}}'=\ensuremath{w_{\B}}$ then the column is $e_{w_\A}$, and \eqref{border} follows. Otherwise, $\ensuremath{w_{\A}}$ and $\ensuremath{w_{\A}}'$ have identical rows in $G$,
which remain identical after deletion of the column for $w_\B$. Thus the rows of $\Gamma'$ indexed by $\ensuremath{w_{\A}}$ and $\ensuremath{w_{\A}}'$ differ only in that the latter
has an additional entry $1$ on the diagonal. We subtract the first of these rows from the second, and
expand the determinant along the resulting row. This removes $\ensuremath{w_{\A}}'$, after which the column indexed by $\ensuremath{w_{\A}}$
is $e_{w_\A}$, and we may remove $\ensuremath{w_{\A}}$ also. This proves \eqref{border}.

As in Section \ref{sec:circular}, for each $m\ge1$ the coefficient of $t^m$ in
$\log(t/(Zp))$ is $\operatorname{tr}(G_1^m)/m$. The trace counts closed walks of
length $m$ with a specified starting vertex. At least one such walk starts at $1^k$
and stays there for all $m$ steps. The claim follows by exponentiation.
\end{proof}

By \eqref{Ytwo},
\[
 Y=t^{-1}(\xi+wE\kappa g)\cdot\frac t{Zp}.
\]
By Lemma \ref{const}(a), the first factor on the right is a series with non-negative coefficients, and its
constant term is one since $a_1=1$. By Lemma \ref{const}(b), $Y_n>0$ for all $n$. This proves Theorem
\ref{half} when one of the words is constant.

\subsection{An average of rational functions}
Suppose now that neither word is constant, so that $k\ge3$. For $0\le y\le4$, let
\begin{equation}\label{vy}
 N_y=\kappa^2+y\xi,\qquad v_y=\frac{N_y}{s\kappa^2+yZp}=\frac{N_y}{sN_y+ywE},
\end{equation}
where the two expressions for $v_y$ agree since $Zp=s\xi+wE$. These are series in $t$ whose coefficients
are polynomials in $y$.
\begin{lemma}\label{average}
\mbox{}
\begin{enumerate}
\item For $n\ge0$,
\[
 Y_n=\frac1\pi\int_0^\pi [t^n]\,v_{4\sin^2\theta}\,d\theta .
\]
\lean{average_a}
\item If $[t^n]v_y>0$ for $0\le y\le4$ and $n\ge0$, then $W_B(n)<\frac12$ for $n\ge0$.
\lean{average_b}
\end{enumerate}
\end{lemma}
\begin{proof}
For a polynomial $f$ in $y$, let $\Phi(f)$ be the average of $f(4\sin^2\theta)$ over $\theta\in[0,\pi]$. Then
$\Phi(y^r)=\binom{2r}r$. We extend $\Phi$ to series in $t$, coefficient by coefficient. Let
$x_y=1/(s\kappa^2+yZp)$. Since $Zp$ has constant term zero, we may expand in powers of $y$. For a series $z$ with
constant term zero, we write $\sigma=(1-4z)^{\frac12}$ for the root with constant term one, so that
\[
 \sum_{l\ge0}\binom{2l}lz^l=\frac1\sigma,\qquad \sum_{l\ge0}\binom{2l+2}{l+1}z^l=\frac4{\sigma(1+\sigma)} .
\]
The second identity follows from the first since $4z=(1-\sigma)(1+\sigma)$. We set $z=-Zp/(s\kappa^2)$. By \eqref{rho},
$s\rho^2=s\kappa^2+4Zp$, whence $\sigma=\rho/\kappa$ and
\[
 \Phi(x_y)=\frac1{s\kappa^2}\cdot\frac{\kappa}{\rho}=\frac g\kappa,\qquad
 \Phi(yx_y)=\frac4{s\rho(\rho+\kappa)} .
\]
By \eqref{Yone}, with $wE=Zp-s\xi$ and $4Zp=s(\rho-\kappa)(\rho+\kappa)$,
\begin{align*}
 Y&=\frac1s\left(1-\frac{\rho-\kappa}\rho+\frac{4\xi}{\rho(\rho+\kappa)}\right)
 =\kappa g+\frac{4\xi}{s\rho(\rho+\kappa)}\\
 &=\kappa^2\Phi(x_y)+\xi\Phi(yx_y)=\Phi(v_y).
\end{align*}
This proves (a). Part (b) follows, since $Y_n=2^n(1-2W_B(n))$ and $[t^n]v_y$ is a polynomial in $y$.
\end{proof}

\subsection{Long words}
Let $\tau=\frac{27}{50}$. For a series $f$ in $t$ with complex coefficients we write
$\|f\|=\sum_{n\ge0}|[t^n]f|\tau^n$, allowing the value $+\infty$.
For series of finite norm, the triangle inequality and the formula for
coefficients of a product give $\|f+f'\|\le\|f\|+\|f'\|$ and
$\|ff'\|\le\|f\|\,\|f'\|$. If in addition $f$ has
constant term zero and $\|f\|<1$, then $\|1/(1-f)\|\le1/(1-\|f\|)$.
\begin{lemma}\label{growth}
Let $0\le y\le4$. For $y>0$ suppose that $y\tau^{k-1}\|E/N_y\|\le2-1/\tau$. Then $[t^n]v_y>0$ for all $n\ge0$.
\lean{growth}
\end{lemma}
\begin{proof}
For $y=0$ we have $v_y=1/s$ and the conclusion is immediate.
Fix $y>0$. We write $V_n=[t^n]v_y$ and $H_y=E/N_y$. By \eqref{vy}, $sv_y=1-ywH_yv_y$, so that $V_0=1$ and, for $n\ge1$,
\[
 V_n=2V_{n-1}-y\sum_{l\ge0}([t^l]H_y)\,V_{n-k-l},
\]
where $V_i=0$ for $i<0$. We claim that $V_n\ge\tau^{-1}V_{n-1}>0$ for $n\ge1$. If this holds for smaller values
of $n$, then $0\le V_{n-k-l}\le\tau^{k-1+l}V_{n-1}$, and hence
$V_n\ge(2-y\tau^{k-1}\|H_y\|)V_{n-1}\ge\tau^{-1}V_{n-1}$.
\end{proof}

In order to bound $\|1/N_y\|$, let $y=4\sin^2\theta$ and $\zeta=e^{2\mathrm i\theta}$. Since
$y=2-\zeta-\zeta^{-1}$ and $\kappa=1+b-a$, we have
\[
 N_y=(1+b-\zeta a)(1+b-\zeta^{-1}a)-ycd .
\]
If $\|a\|+\|b\|<1$, the inverse of each of the two factors has norm at most $1/(1-\|a\|-\|b\|)$, and therefore
\begin{equation}\label{inverse}
 \left\|\frac1{N_y}\right\|\le\frac1{(1-\|a\|-\|b\|)^2-4\|c\|\,\|d\|}
\end{equation}
whenever the denominator is strictly positive. By Lemma \ref{growth}, the coefficients of $v_y$ are strictly
positive for $0\le y\le4$ provided $\|a\|+\|b\|<1$, the denominator in
\eqref{inverse} is strictly positive, and
\begin{equation}\label{enough}
 \frac{4\tau^{k-1}(1+\|a\|+\|b\|+\|c\|+\|d\|)}{(1-\|a\|-\|b\|)^2-4\|c\|\,\|d\|}\le2-\frac1\tau=\frac4{27} .
\end{equation}

We assume in the rest of this subsection that neither word is constant, and that either $k\ge12$, or $k\ge10$
and $\ensuremath{w_{\A}}$ does not alternate. By Lemma \ref{average} it suffices to prove \eqref{enough}, or the hypothesis of
Lemma \ref{growth}.

\step{Self-overlaps}
We have $a_1=b_1=0$. If $\ensuremath{w_{\B}}$ alternates then $b_2=1$, whence $a_2=1$ since the first shift at which $a$ and $b$ differ
is in favour of $\ensuremath{w_{\A}}$. Then $\ensuremath{w_{\A}}$ alternates also, and $a\equiv b$, a contradiction. Hence $\ensuremath{w_{\B}}$ does not alternate. Let $v$ be
the self-overlap polynomial of a word of length $k\ge10$ that is neither constant nor alternating. By the
theorem of Fine and Wilf \cite{FW}, a word with periods $m$ and $n$, whose highest common factor $l$
satisfies $m+n-l\le k$, has period $l$. If $v_3=1$ then $v_4=v_5=v_7=0$, and if $v_3=0$, $v_4=1$ then $v_5=v_6=0$.
If $v_3=v_4=0$ then $\|v\|\le\tau^5/(1-\tau)<0.0999$. Therefore,
\begin{equation}\label{selfnorm}
 \|v\|\le\begin{cases}\tau^3+\tau^6+\tau^8/(1-\tau)<0.1980&\text{in general},\\
 \tau^4+\tau^7/(1-\tau)<0.1142&\text{if }v_3=0.\end{cases}
\end{equation}
If $\ensuremath{w_{\A}}$ alternates and $k\ge12$, then $\|a\|\le\tau^2+\tau^4+\tau^6+\tau^8+\tau^{10}/(1-\tau)<0.4133$.

\step{Cross-overlaps}
Let $i$, $h$ be the least shifts with $c_i=1$, $d_h=1$, taking the least shift to be $\infty$ when no such overlap occurs.
Put $m=i+h$, with $\tau^\infty=0$. We distinguish four
cases:
\begin{itemize}
\item[(i)] $\ensuremath{w_{\A}}$ alternates,
\item[(ii)] $\ensuremath{w_{\A}}$ does not alternate, and either $cd=0$ or $m\ge9$,
\item[(iii)] $\ensuremath{w_{\A}}$ does not alternate, and $k/2<m\le8$,
\item[(iv)] $\ensuremath{w_{\A}}$ does not alternate, and $m\le8$, $m\le k/2$.
\end{itemize}
Note that $\|c\|\le\tau^i/(1-\tau)$ and $\|d\|\le\tau^h/(1-\tau)$. If $c$ or $d$ vanishes, or if $m\ge9$ (in which
case $i\ge5$ or $h\ge5$), it follows that
\begin{equation}\label{cross}
 \|c\|\,\|d\|\le\frac{\tau^m}{(1-\tau)^2},\qquad \|c\|+\|d\|\le\frac{\tau+\tau^5}{1-\tau}<1.2738,
\end{equation}
where $\tau^m$ is interpreted as zero if $cd=0$.

(i) If $m<k$, then the first $k-i$ letters and the last $k-h$ letters of $\ensuremath{w_{\B}}$ alternate, and these two
strings overlap, so that $\ensuremath{w_{\B}}$ alternates, a contradiction. Hence $cd=0$ or $m\ge k\ge12$, and
$\|c\|\,\|d\|<0.0054$ by \eqref{cross}. By \eqref{selfnorm}, $\|a\|+\|b\|<0.6113$. The left side of
\eqref{enough} is at most $0.69\times\frac4{27}$.

(ii) By \eqref{cross}, $\|c\|\,\|d\|<0.0185$. By \eqref{selfnorm}, $\|a\|+\|b\|<0.3960$, and the left side of
\eqref{enough} is at most $0.97\times\frac4{27}$.

(iii) Since $k\ge10$ we have $6\le m\le8$ and $m<k$. By the first observation in the proof of Lemma
\ref{fib}, both words have period $m$. We claim that neither has period three. If $m\in\{7,8\}$, a word with
period three would be constant by \cite{FW}, since $3$ and $m$ are coprime and $3+m-1\le k$. Let $m=6$, and suppose that one of the words has period three. One of $i$, $h$ is at most
three, and so the two words have in common a string of length at least $k-3\ge6$. Since each is
determined by its period six and any six consecutive letters, both have period three and are segments of the same
doubly infinite string of period three. Hence $c_n=1$ for some $n\le3$, and $d_n=1$ for some $n\le3$. As $\ensuremath{w_{\A}}\ne \ensuremath{w_{\B}}$, neither least shift
equals three, and their sum $m$ is a multiple of three, so that $m=3$, a contradiction. By \eqref{selfnorm}, $\|a\|+\|b\|<0.2283$.

Let $S$ be the suffix of $\ensuremath{w_{\A}}$ of length $k-i$, which is a prefix of $\ensuremath{w_{\B}}$, and let $S'$ be the suffix of $\ensuremath{w_{\B}}$ of length
$k-h$, which is a prefix of $\ensuremath{w_{\A}}$. By the second observation in the proof of Lemma \ref{fib}, $S$ is constant if
$c_{i+1}=1$, and $S'$ is constant if $d_{h+1}=1$. They are not both constant, since they are a suffix and a prefix
of $\ensuremath{w_{\A}}$ whose lengths sum to more than $k$, and $\ensuremath{w_{\A}}$ would be constant. Hence
\[
 \|c\|\,\|d\|\le\frac{\tau^6}{1-\tau}\left(1+\frac{\tau^2}{1-\tau}\right)<0.0881 .
\]
If $i=1$ and $c_2=1$, then $\ensuremath{w_{\A}}=xz^{k-1}$ and $\ensuremath{w_{\B}}=z^{k-1}y$ with $x,y\ne z$, so that the words are reversals of one another and $a\equiv b$.
This contradiction shows that $i=1$ implies $c_2=0$. Similarly $h=1$ implies $d_2=0$. If $i=1$ or $h=1$, then the other is at least five, and
\[
 \|c\|+\|d\|\le\tau\left(1+\frac{\tau^2}{1-\tau}\right)+\frac{\tau^5}{1-\tau}<0.9822 .
\]
Otherwise both are at least two and one is at least three, so that
$\|c\|+\|d\|\le(\tau^2+\tau^3)/(1-\tau)<0.9822$ also.
The left side of \eqref{enough} is at most $0.96\times\frac4{27}$.

(iv) Since $m\le k/2$, both words have
period $m$. Let $m'$ be the least period of $\ensuremath{w_{\A}}$. By \cite{FW}, $m'$ divides $m$. The suffix $S$ of $w_\A$ of length $k-i$ has
length at least $m$ and is contained in both words, and each word is determined by its period $m$ together with
any $m$ consecutive letters. Hence $\ensuremath{w_{\A}}$ and $\ensuremath{w_{\B}}$ are segments of the same doubly infinite string, with least period $m'$. Neither word is constant or alternating, and therefore $m'\ge3$. Two segments of this
string of the same length at least $m'$ are equal if and only if their starting positions agree modulo $m'$. Let $1\le n\le k-m'$. Then
$a_n=1$ if and only if $m'$ divides $n$, and the same holds for $b_n$. Furthermore, there exists a residue $u$ modulo $m'$, non-zero since
$\ensuremath{w_{\A}}\ne \ensuremath{w_{\B}}$, such that $c_n=1$ if and only if $n\equiv u$, and $d_n=1$ if and only if $n\equiv-u$. It follows
that $m'=i+h=m$. We write $G_m=1/(1-t^m)$. Then
\[
 a=G_m-1+\epsilon_1,\quad b=G_m-1+\epsilon_2,\quad c=t^iG_m+\epsilon_3,\quad d=t^hG_m+\epsilon_4,
\]
where each $\epsilon_l$ has coefficients in $\{-1,0,1\}$ and has order at least $k-m+1$. The last number is at
least eight if $m=3$, and at least six if $m\ge4$. Hence $\|\epsilon_l\|\le\epsilon$, where $\epsilon=\tau^8/(1-\tau)<0.0158$ if
$m=3$, and $\epsilon=\tau^6/(1-\tau)<0.0540$ if $m\ge4$. The main terms combine to give
\[
 (G_m-1)+(G_m-1)^2-t^mG_m^2=G_m\{G_m(1-t^m)-1\}=0,
\]
and therefore
\begin{align*}
 \xi&=\epsilon_1G_m+\epsilon_2(G_m-1)+\epsilon_1\epsilon_2-\epsilon_3t^hG_m-\epsilon_4t^iG_m-\epsilon_3\epsilon_4,\\
 N_y-1&=-2(\epsilon_1-\epsilon_2)+(\epsilon_1-\epsilon_2)^2+y\xi .
\end{align*}
Let $r=\tau^m$ and $z=\tau+\tau^{m-1}$. Since $i+h=m$ and both
shifts are positive, convexity gives $\tau^i+\tau^h\le z$. We have
$\|G_m\|=1/(1-r)$ and $\|G_m-1\|=r/(1-r)$. Thus
\begin{align*}
 \|\xi\|&\le\epsilon\frac{1+r+z}{1-r}+2\epsilon^2,\\
 \|N_y-1\|&\le4\epsilon+4\epsilon^2+4\|\xi\|,\\
 \|E\|&\le1+\frac{2r+z}{1-r}+4\epsilon.
\end{align*}
For $m=3$ these bounds give $\|N_y-1\|<0.22$ and $\|E\|<2.43$.
For $m\ge4$ we use $r\le\tau^4$ and $z\le\tau+\tau^3$ to obtain
$\|N_y-1\|<0.68$ and $\|E\|<2.17$. In
either case $4\tau^{k-1}\|E\|/(1-\|N_y-1\|)$ is at most $0.72\times\frac4{27}$, and Lemma \ref{growth} applies. This
completes the proof of Theorem \ref{half} for long words.

\section{Remaining proof for the larger winning-probability}\label{sec:half-analytic-proof}
We complete the proof that each player wins with probability strictly less than
$\frac12$. For words of length at least five, we group the remaining pairs according
to how soon one word can follow the other, allowing the two occurrences to overlap.
We treat words of lengths three and four separately.

\begin{proof}[Proof of Theorem~\ref{half} for the remaining nonconstant cases]
Subscripts denote coefficients. In particular,
$a_i=1$ means that $w_{\A}$ has period $i$. The equal-index and constant-word cases were
handled above. At length two the two nonconstant words have equal indices, so here $k\ge3$.
Throughout this argument, $f\ge0$ means that every coefficient of the formal power series $f$
is non-negative, and $f\pos$ means
that every coefficient is strictly positive.

\subsection{Identities for the remaining cases}
Set
\begin{gather*}
 s=1-2t,\quad w=t^k,\quad E=1+a+b-c-d,\\
 \kappa=1-a+b,\quad \xi=a+ab-cd,\quad L=\kappa+2\xi .
\end{gather*}
Let $Y=\sum_{n\ge0}2^n(1-2W_B(n))t^n$.
We use the first-return identities from Section \ref{sec:returns}, the coefficient identity
\eqref{green}, and the root identities \eqref{Yone}, \eqref{Ytwo} and \eqref{bobwins} proved above. In this notation put
\begin{gather*}
 Z=s((1+a)(1+b)-cd)+w(1+E),\\
 Zp=s\xi+wE,\qquad Zq=s(b+ab-cd)+wE .
\end{gather*}
Here $q$ counts first returns from $\ensuremath{w_{\B}}$ to $\ensuremath{w_{\B}}$ before $\ensuremath{w_{\A}}$.
The root calculation above gives
\[
g=1/(s\rho),\q \rho=2\psi-\kappa,\q
1/\psi=1-qJ,\q s\psi(\psi-\kappa)=Zp,\q Zg\ge0,
\]
 and
\[
 sY=1-2wEg/\psi,\qquad ZpY=\xi+wE\kappa g .
\]
By \eqref{green}, $J$ has non-negative coefficients and constant coefficient one, so $J\ge1$.
Write $D=qJ\ge0$. Since neither word is constant, both constant strings of each positive length avoid $\ensuremath{w_{\A}},\ensuremath{w_{\B}}$ on the circle. The trace formula of Section \ref{sec:circular} gives
$-\log Z\ge2\sum_{m\ge1}t^m/m$, whence $1/Z\ge(1-t)^{-2}$ and $g\ge0$.
All the input identities therefore apply under the hypotheses of the theorem.

\subsection{The multiplier}
Substitute $wE=s\psi(\psi-\kappa)-s\xi$ in the expression for $sY$. Since $1/s=(2\psi-\kappa)g$, this gives
\[
 Y=g(\kappa+2\xi/\psi)=g(L-2\xi D).
\]
In the rest of this section $R$ denotes a polynomial in $t$. The first-return
matrix of Section \ref{sec:returns} will no longer be needed. For any polynomial
$\lambda$ in $t$ put
\[
 \mathcal{F}=(s+\lambda w)^{-1},\qquad R=\lambda L-2E,\qquad S=E-\lambda\xi .
\]
Adding $\lambda wY$ to $sY$ gives
\begin{equation}
 Y=\mathcal{F}+wg\{\mathcal{F}R+2D\,\mathcal{F}S\}.                                   \label{1}
\end{equation}
It suffices to show $\mathcal{F}\pos$ and $\mathcal{F}R,\mathcal{F}S\ge0$. The choice $\lambda=2$ cancels the constant term of $R$. When a cross-overlap occurs at a small shift $j$, the term $2t^j$ that it contributes to $R$ allows us to subtract $t^j$ from $\lambda$. This adds $t^j\xi$ to $S$ and also changes the growth of $\mathcal{F}$.

\subsection{Lengths at least five}\label{sec:half-analytic}
\subsubsection{Bounds for shifted coefficients}\label{sec:shift-bound}
Reversing both words interchanges $c,d$ and preserves the probabilities. Choose as follows, reversing if necessary.
\[
\begin{array}{c|c|c}
\text{condition}&\lambda& x\\ \hline
 c_1=1&2-t&8/15\\
 c_1=d_1=0,\ c_2=1&2-t^2&6/11\\
 c_1=d_1=c_2=d_2=0&2&5/9
\end{array}
\]
Writing $\mathcal{F}_n=\co n \mathcal{F}$ and taking $\mathcal{F}_n=0$ for $n<0$, we have
\begin{equation}
 \mathcal{F}_0=1,\qquad x^{-1}\mathcal{F}_{n-1}\le \mathcal{F}_n\le2\mathcal{F}_{n-1}\quad(n\ge1).                 \label{2}
\end{equation}
Indeed $\mathcal{F}_n=2^n$ for $0\le n<k$. For $\lambda=2-t^j$ the amount subtracted from $2\mathcal{F}_{n-1}$ is $2\mathcal{F}_{n-k}-\mathcal{F}_{n-k-j}$. It is nonnegative by induction. For $n\ge k+j$ it is at most $(2-2^{-j})x^4 \mathcal{F}_{n-1}$, and $2-(2-2^{-j})x^4\ge1/x$ for the two indicated choices. For $n=k$ the ratio is $2-2^{2-k}\ge15/8$ and at $n=k+1$ when $j=2$ it is $2-4/(2^k-2)\ge 28/15$. For $\lambda=2$ use $2-2x^4\ge1/x$.

Below, to bound a nonnegative series $P$ times $\mathcal{F}$ above by $P(x)\mathcal{F}$ we use \eqref{2} whenever $P(x)$ is finite. In the other direction $\mathcal{F}_{n-i}\ge2^{-i}\mathcal{F}_n$ only for $n\ge i$.
In particular $(1-t^j)\mathcal{F}$ and $(1-t^j)^2\mathcal{F}$ are nonnegative for $j=1,2$.
For the square with $j=1$ use $1-2x+1/4>0$ from degree two onwards, with linear coefficient zero. For $j=2$ use $1-2x^2>0$.
We have $a_1=b_1=0$. A word of period two is alternating, and if $w_{\B}$ alternates then $w_{\A}$ must also, by the index order, giving equality. Thus $b\le t^3/(1-t)$, and either $a\le t^3/(1-t)$ or $a\le t^2/(1-t^2)$. Both of these upper bounds, when evaluated at $t=5/9$,
are less than $1/2$.  Since $0<x\le 5/9$, it follows that $a(x)<1/2$ and $b(x)<1/2$.
Consequently,
\[
 (1-a-b)\mathcal{F}\ge0,\qquad (1-\lambda a)\mathcal{F}\ge0,\qquad \lambda \mathcal{F}\ge0 .
\]

\subsubsection{Reduction when $c_j=1$, $j \in\{1,2\}$}\label{sec:shift-reduction}
Write $u=t^j$ and $e=c-u$. Direct expansion gives
\begin{align*}
 R&=u(1-a-b)+2e(1-\lambda d)+2d(1-u)^2+2\lambda ab,\\
 S&=(1-u)(1-a)-e+b(1-\lambda a)-d(1-u)^2+\lambda de .
\end{align*}
In either row $d_1=0$. For $j=1$ this follows since overlaps in both directions at shift one would force period two in both words. In general opposite overlaps at shifts $i,h$ force period $i+h$ in both words when $i+h<k$, by composing the two equalities. Consecutive overlaps in one direction force the longer common string to be constant, by comparing adjacent letters.

We cannot have $d_2=d_3=1$. Otherwise the prefix of $w_{\A}$ of length $k-2$ is constant and $\ensuremath{w_{\A}}$ has period $j+2$. This makes $w_{\A}$ constant unless $j=2,k=5$. In that case $w_{\A}=zzzyz$ and $\ensuremath{w_{\B}}=zyzzz$ for letters $z,y$, by the two overlaps at shift two. These are reversals. Thus
\[
 d(x)\le\max\{x^3/(1-x),x^2+x^4/(1-x)\}<1/2
 \qquad(x\le6/11).
\]
Hence $(1-\lambda d)\mathcal{F}\ge(1-2d)\mathcal{F}\ge0$, and $\mathcal{F}R\ge0$. To prove $\mathcal{F}S\ge0$ it suffices to bound the following cost by $\mathcal{F}$. At degree $n$ we call the coefficient of the following
series divided by $\mathcal{F}_n$ the ratio.
\begin{equation}
 [u+(1-u)a+e+d(1-u)^2]\mathcal{F}.                                                 \label{3}
\end{equation}

\subsubsection{An overlap at shift one}\label{sec:shift-one}
Here $x=8/15$. The common string $T$ of length $k-1$ is nonconstant, since otherwise the exterior letters are both forced and the words are reversals. Thus $c_2=0$. If $c_3=1$ then $T$ has period two by comparing its first and last $k-3$ letters. At least one word must then alternate. Indeed, if neither does, each repeats the adjacent end letter of $T$, and the words are reversals up to complementation. Hence $\ensuremath{w_{\A}}$ alternates in this case.

If $\ensuremath{w_{\A}}$ alternates, $\ensuremath{w_{\B}}$ ends in a repeated letter, so $d\le t^{k-1}$. Only odd shifts occur in $c$, giving $e\le ta$. The cost in \eqref{3} is at most
\[
 [t+a+t^{k-1}(1-t)^2]\mathcal{F} .
\]
At degree $k-1$ its ratio to $\mathcal{F}_{k-1}$ is at most $1/2+1/3+1/16<1$. At smaller degrees the last term vanishes. At larger degrees use $(1-t)^2\mathcal{F}=1+t^2\mathcal{F}-\lambda w\mathcal{F}\le1+t^2\mathcal{F}$. The ratio is at most
$x+x^2/(1-x^2)+x^6<1$.

Otherwise $e\le t^4/(1-t)$, $a\le t^3/(1-t)$, and
$d(1-t)^2 \mathcal{F}\le t^2(1-t)\mathcal{F}$. Through degree three the cost is bounded by $(t+t^2+t^3)\mathcal{F}$, which suffices. For $n\ge4$ the last term in \eqref{3} costs at most $x^2 \mathcal{F}_n/2$, by \eqref{2}. If $k=5$, $e\le t^4$ and $(1-t)a\mathcal{F}\le t^3 \mathcal{F}$, giving the bound
$x+x^2/2+x^3+x^4<1$ for the ratio.
For $k\ge6$ periods three and four together force constancy, since the first six letters of a word of period three are two copies of a triple, and period four equates all three letters. Thus either $a\le t^4/(1-t)$ or $a\le t^3+t^5/(1-t)$. The ratio is at most
\[
 x+x^2/2+\max\{x^4,x^3/2+x^5\}+x^4/(1-x)<1 .
\]

\subsubsection{An overlap at shift two and none at shift one}
Here $x=6/11$ and $u=t^2$. If $c_3=1$ the common string of length $k-2$ is constant. A period at most $k-2$ in either word would force constancy. Hence $a=t^{k-1}$ and $b=0$. If the common letter is $z$ and the other letter is $y$, $\ensuremath{w_{\A}}=zyz^{k-2}$ and $w_{\B}$ ends in $y$. Its suffix can be a prefix of $w_{\A}$ only at length two. Thus $d\le t^{k-2}$. The ratio in \eqref{3} is at most
\[
 x^2+x^4+x^3/(1-x)+x^3<1,
\]
using $(1-u)\mathcal{F},(1-u)^2\mathcal{F}\le \mathcal{F}$.

Suppose $c_3=0$. We have $(1-u)a\mathcal{F}\le x^2\mathcal{F}$, since the two upper bounds in Section~\ref{sec:shift-bound} give $t^3(1+t)\mathcal{F}$ or $t^2\mathcal{F}$, and $x^3(1+x)<x^2$.
If $d_2=0$, then
\[
 d(1-u)^2 \mathcal{F}\le t^3(1+t)(1-u)\mathcal{F}.
\]
At $n\ge6$, \eqref{2} bounds the right side by $\tfrac34 x^3(1+x)\mathcal{F}_n$. At $n<6$ use $x^3(1+x)\mathcal{F}_n$ and truncate $e$ after degree five. The two bounds for the ratio are
\[
 2x^2+x^4/(1-x)+\tfrac34x^3(1+x)<1,\qquad
 2x^2+x^4+x^5+x^3(1+x)<1 .
\]

If $d_2=1$, put $d=u+d'$. Now $e,d'\le t^4/(1-t)$. In the expression for $S$ in Section~\ref{sec:shift-reduction} retain the term $\lambda ue$ from $\lambda de$. Since $1-\lambda u=(1-u)^2$, the last two costs $e+d(1-u)^2$ in \eqref{3} can together be replaced by $(u+e+d')(1-u)^2$. For degrees $m\ge2$,
\[
 \co m (1-u)^2 \mathcal{F}\le \mathcal{F}_m-(2-x^2)\mathcal{F}_{m-2}\le \big(1-(2-x^2)/4\big)\mathcal{F}_m.
\]
Apply this saving only to $u(1-u)^2\mathcal{F}$ for $n\ge4$. For the terms involving $e,d'$ use $(1-u)^2\mathcal{F}\le \mathcal{F}$. If $k=5$ then $e,d'\le t^4$. If $k\ge6$ then $\ensuremath{w_{\A}}$ has period four, so it cannot have period three by Section~\ref{sec:shift-one}. Thus $(1-u)a\mathcal{F}\le t^4(1+t)\mathcal{F}$ in this latter case. The bounds for $n\ge4$ are respectively
\begin{align*}
 2x^2+\big(1-(2-x^2)/4\big)x^2+2x^4 &<1,\\
 x^2+x^4(1+x)+\big(1-(2-x^2)/4\big)x^2+2x^4/(1-x)&<1 .
\end{align*}
At $n<4$ the bound $3x^2<1$ suffices.

\subsubsection{No cross-overlap at either shift}
Here $\lambda=2$ and $x=5/9$. Put $T=t^3/(1-t)$. We have $c,d\le T$, $2T(x)<1$, so
\[
\mathcal{F}R=2\mathcal{F}(c(1-d)+d(1-c)+2ab)\ge0.
\]
 Also,
\[
 S=1-a-(c+d-2cd)+b(1-2a).
\]
In bounding $(c+d-2cd)\mathcal{F}$ above we may increase $c,d$ separately up to $T$, since $(1-2T)\mathcal{F}\ge0$. If $k=5$, simply use $c,d\le t^3+t^4$ and
$x^2/(1-x^2)+2x^3+2x^4<1$.
For $k\ge6$ at most one direction has both shifts three and four. Otherwise the prefix and suffix of each word of length $k-3$ are constant. They overlap for $k>6$, and for $k=6$ the words are reversals.
By reversing both words if necessary, we may suppose that $d_3$ and $d_4$ are not both one. If $d_3=0$ increase $d$ to $tT$, and otherwise increase it to $T-t^4$. In the first case
\[
 T+tT-2tT^2\le t^3+2t^4+2t^5+2t^6 ,
\]
and in the second
\[
 T+(T-t^4)-2T(T-t^4)\le2t^3+t^4+2t^5 .
\]
These follow by expanding the geometric series. Both upper bounds evaluated at $x$, even after adding $x^2/(1-x^2)$ to cover $a$, are less than one. This proves $\mathcal{F}S\ge0$ and finishes the argument for $k\ge5$.

\subsection{Lengths three and four}\label{sec:half-four}
\subsubsection{$w_{\A}$ has a single proper border of length one}
The index order forces $w_{\A}$ to have a border. At lengths three and four the possibilities for nonconstant $w_{\A}$ are a sole border of length one, or an alternating word of length four. In the first case $a=t^{k-1}$, $b=0$. Thus $w_{\A}$ has equal end letters and $w_{\B}$ has unequal end letters. Exactly one of $c,d$ has a term of degree $k-1$.

Write $P=Zp/t^i$, $X_0=\xi/t^i$, where $i$ is the least period of $\ensuremath{w_{\A}}$ in the cases below. We shall also use the identity
\begin{equation}
 Y=X_0/P+t^{k-i}(E\kappa/P)g .                                              \label{4}
\end{equation}
In each use of \eqref{4} we check $X_0/P\pos$ and $E\kappa/P\ge0$.
If there is no earlier cross-overlap then $P=1-t$, $X_0=E=1$, and \eqref{4} suffices.
If $c_1=1$, after possible reversal, write $\ensuremath{w_{\A}}=zTz$. The second letter of $\ensuremath{w_{\A}}$ must differ from $z$. Otherwise $k=4$, $\ensuremath{w_{\A}}=zzvz$ with $v\ne z$, and $\ensuremath{w_{\B}}=zvzv$ would alternate. Hence $\ensuremath{w_{\B}}$ starts in the other letter and ends in $z$. The common string of length $k-1$ is nonconstant, excluding $c_2$, and the last two letters of $\ensuremath{w_{\B}}$ are $zz$, excluding a reverse overlap of length two. Therefore $c=t$, $d=t^{k-1}$, $P=(1-t)^2$ and $X_0=E=1-t$. Again
\eqref{4} suffices, as $\kappa=1-t^{k-1}$.

This leaves $k=4$ and a cross-overlap at shift two but none at shift one. Choose the direction so that
\[
 c=t^2+\epsilon t^3,\quad d=h t^2+(1-\epsilon)t^3,\quad
 \epsilon,h\in\{0,1\},\quad h\le\epsilon .
\]
When both directions have shift two we have chosen the one with shift three as well. Put $Q=1-t-t^2$. For $\lambda=2-t^2$ we have $\mathcal{F}=1/((1-t)(1-t^3)Q)\pos$.
The formula in Section~\ref{sec:shift-reduction} for $R$ still holds. Each of $1-t^3$, $1-\lambda d$ and $(1-t^2)^2$ divided by $Q$ is nonnegative. Indeed $d$ is zero, $t^2$ or $t^3$, and the coefficients of $1/Q$ are nondecreasing and at least double over two steps. Thus $\mathcal{F}R\ge0$.
When $h=0$,
\[
 S=Q(1+t+t^2)+t^4+t^5+(1-\epsilon)(2-t^2)t^5,
\]
which becomes nonnegative after division by $Q$.
When $h=1$,
\[
 S=Q(1+t-t^3)+t^4+2t^5-t^6-t^7.
\]
Here $(1+t-t^3)/(1-t)\ge0$, and the remaining terms divided by $Q$ are nonnegative by monotonicity. Hence $\mathcal{F}S\ge0$.

\subsubsection{The alternating word of length four}
Take $\ensuremath{w_{\A}}=0101$, so $a=t^2$. Use \eqref{4} with $i=2$.
If $c_1=1$, then $\ensuremath{w_{\B}}=1011$ since $\ensuremath{w_{\B}}$ cannot alternate. Thus $b=t^3$, $c=t+t^3$, $d=0$ and
\[
 X_0=1+t^3,\quad P=(1-t)^2-t^4,\quad E=1-t+t^2,\quad \kappa=1-t^2+t^3.
\]
Both $E/(1-t)$ and $\kappa/(1-t)$ are nonnegative, so the geometric expansion in $t^4/(1-t)^2$ proves the assertion. Reversal and complementation give the case $d_1=1$.

If the first cross-overlap is at shift two, take $c_2=1$. The word $w_{\B}$ begins with $01$ and cannot end in $01$, so $c=t^2$ and $d=b\in\{0,t^3\}$. Thus $X_0=E=1$, $P=(1-t)^2$, and \eqref{4} applies.

Otherwise $w_{\B}$ cannot have equal end letters. For end letters zero, avoiding initial $01$ and constancy forces $w_{\B}=0010$, giving $d_1=1$. Reversal followed by complementation treats end letters one. Hence $b=0$ and either $c=d=t^3$ or $c=d=0$. In the former case
\[
 X_0=1-t^4,\qquad P=(1-t)^2,\qquad E=(1-t)(1+t+2t^2),
\]
and \eqref{4} applies with $\kappa=1-t^2$.

Finally let $c=d=0$. Then $L=E=1+t^2$, $\xi=t^2$, and $D=qJ=wLJ/Z$. In particular $Y\le Lg$. By the trace argument of Section~\ref{sec:circular},
$(1-t)^2/Z\ge1$ since $T_m\ge2$. Multiplying by the non-negative series
$wLJ(1+t)/(1-t)$ and using $J\ge1$ gives
\[
 \kappa D\ge wL(1-t^2)/(1-t)^2\ge wL(1+2t).
\]
Using \eqref{1} with $\lambda=2$ before division gives
\[
 (s+2w)Y=1+2w\kappa Dg,\qquad
 fY\ge1,\quad f=1-2t+2t^4-(2+4t)t^8 .
\]
To see that $1/f\pos$, let $P_0=(1-t)^2(1-t^2)$. Direct multiplication gives
\[
 P_0(1-2t^3-t^4-2t^5+t^8)-f=t^9(4+2t^2-t^3).
\]
The right side divided by $P_0$ is nonnegative, since $(2-t)/(1-t)\ge0$. Also
$(1-2t^3-t^4-2t^5+t^8)/(1-t^3)\le1$, by pairing $t^8$ with $-t^5$.
Thus $1-f/(P_0(1-t^3))$ is nonnegative with constant term zero. The geometric series now gives $1/f\ge1/(P_0(1-t^3))\pos$. This proves $Y\pos$ in the last case.
\end{proof}

\section{Formal verification}\label{lean}
\begingroup\small

Theorems~\ref{main} and \ref{half} and Proposition~\ref{exact} have been
formally verified in Lean~4 using the mathematical library Mathlib.

The formal proofs follow, in broad outline, the arguments of this paper.
There are, however, some differences. In Section~\ref{sec:logs}, the
application of Rouché's theorem is replaced by an inductive argument. For
certain short words, the formal proof of Theorem~\ref{half} uses finite
calculations checked by the Lean kernel, whereas the proof presented in
Sections~\ref{sec:half-analytic}--\ref{sec:half-four} is analytic.

The asymptotic behaviour of the signed generating function established in
Section~\ref{sec:asymptotic} has been formally verified, including the
positivity of $E(\tfrac12)$ and the existence of a finite limit for the
remainder after subtraction of the leading singular term. The deduction of
the asymptotic formula \eqref{asym} for $\Delta_n$ has been verified subject
to the two probability estimates of Janson, Nica and Segert
\cite[Thm~1.1]{JNS}. The proofs of these estimates have not been
formalised in the present work.

The formal development uses only the standard axioms of Lean, namely
\texttt{propext}, \texttt{Classical.choice} and \texttt{Quot.sound}. It
contains no admitted proofs or additional axioms.

The Lean formalisation, together with the manuscript and instructions for reproducing the verification, is available in the AbSharp2-reproduction directory (\url{https://github.com/jeffgrimmett/AbSharp2-reproduction}). The folder contains the source files and a README describing how to build the manuscript and check the Lean development.

\par\endgroup

\section*{Declaration}

The authors have no conflict of interest, and no data arose in this work.
GPT-6.3 Astra and Claude Opus 5.6 assisted extensively with the mathematical
arguments, the preparation of the manuscript and the Lean formalisation.
The authors checked the formal definitions and statements against the
corresponding mathematical claims, and accept responsibility for the
mathematical content of the paper.

This paper is an account of the authors' first experimentation with AI-assisted mathematics.

\input{AbSharp2-arxiv.bbl}

\end{document}

%% file: AbSharp2-arxiv.bbl
\providecommand{\bysame}{\leavevmode\hbox to3em{\hrulefill}\thinspace}
\providecommand{\MR}{\relax\ifhmode\unskip\space\fi MR }
\providecommand{\MRhref}[2]{%
  \href{http://www.ams.org/mathscinet-getitem?mr=#1}{#2}
}
\providecommand{\href}[2]{#2}